\pdfoutput=1
\documentclass[11pt,a4paper]{article}

\usepackage[utf8]{inputenc}
\usepackage[T1]{fontenc}
\usepackage{lmodern}
\usepackage{microtype}
\usepackage[margin=1in]{geometry}
\usepackage{amsmath,amssymb,amsthm,mathtools}
\usepackage{xcolor}
\usepackage{tikz}
\usepackage{subcaption}
\usepackage[colorlinks=true,linkcolor=blue!60!black,citecolor=green!45!black,urlcolor=blue!60!black]{hyperref}
\hypersetup{%
  pdftitle={Monotonicity of Expected Face Numbers of Random Polytopes in R\textthreesuperior},
  pdfauthor={Dror Aiger},
  pdfsubject={Stochastic geometry: monotonicity of expected face numbers of random polytopes},
  pdfkeywords={random polytopes, convex hulls, face numbers, monotonicity, Efron's identity, cap centroid bodies}
}

\numberwithin{equation}{section}

\theoremstyle{plain}
\newtheorem{theorem}{Theorem}[section]
\newtheorem{lemma}[theorem]{Lemma}
\newtheorem{proposition}[theorem]{Proposition}

\theoremstyle{definition}
\newtheorem{definition}[theorem]{Definition}

\DeclareMathOperator{\Vol}{Vol}
\DeclareMathOperator{\Area}{Area}
\DeclareMathOperator{\conv}{conv}
\DeclareMathOperator{\intr}{int}
\DeclareMathOperator{\Unif}{Unif}
\DeclareMathOperator{\Binomial}{Binomial}
\DeclareMathOperator{\sgn}{sgn}

\newcommand{\R}{\mathbb{R}}
\newcommand{\E}{\mathbb{E}}
\newcommand{\Prob}{\mathbb{P}}
\newcommand{\Sph}{\mathbb{S}}
\newcommand{\cB}{\mathcal{B}}
\newcommand{\cF}{\mathcal{F}}
\newcommand{\cG}{\mathcal{G}}
\newcommand{\cH}{\mathcal{H}}
\newcommand{\cQ}{\mathcal{Q}}
\newcommand{\cT}{\mathcal{T}}
\newcommand{\cW}{\mathcal{W}}
\newcommand{\ind}{\mathbf{1}}

\title{Monotonicity of Expected Face Numbers\\ of Random Polytopes in $\R^3$}
\author{Dror Aiger\\
\small Google, Tel Aviv, Israel\\
\small \texttt{aigerd@google.com}}
\date{\today}

\begin{document}

\maketitle

\begin{abstract}
Let $K \subset \R^3$ be a convex body, and let $P_n = \conv(X_1,\dots,X_n)$ be the convex hull of $n$ independent points drawn uniformly from $K$. We prove that for every convex body $K \subset \R^3$ and every integer $n \ge 4$, the expected numbers of vertices, edges, and facets of $P_n$ are strictly increasing in $n$. More precisely,
\[
  \E[f_0(P_{n+1})] - \E[f_0(P_n)] > \frac{n-1}{2^{n-2}} > 0.
\]
By Efron's identity, this is equivalent to
\[
  (n+1)\E[\Vol_3(K \setminus P_n)] - n\E[\Vol_3(K \setminus P_{n-1})] > \frac{n-1}{2^{n-2}}\Vol_3(K).
\]
The argument applies directly to an arbitrary convex body $K$, without smoothness or curvature assumptions. Normalizing $K$ to have unit volume and centroid at the origin, we express $\E[\Vol_3(P_n)]$ in terms of the volume $v_K(w)$ of Dupin's $w$-centroid body $\cB_w(K)$ via an empirical lift zonotope in $\R^4$. Using the symmetry between $w$ and $1-w$, we fold the forward difference onto $w \in (0,1/2]$ and reduce the theorem to the inequality $v_K(w) - wv_K'(w) < 1$. Passing to radial coordinates yields a pointwise inequality along rays from the centroid, which we establish by slicing the body, coupling parallel slices via monotone rearrangement, and bounding the resulting cumulative moment by an explicit subsolution. The proof was discovered using an experimental harness built on Gemini 4 Carbon.

\medskip
\noindent\textbf{Keywords:} random polytopes, convex hulls, face numbers, monotonicity, Efron's identity, cap centroid bodies.\\
\noindent\textbf{2020 Mathematics Subject Classification:} 52A22 (primary); 60D05, 52B05, 52A15 (secondary).
\end{abstract}

\section{Introduction}

Let $K \subset \R^d$ be a convex body (a compact convex set with nonempty interior), and let $X_1, X_2, \dots$ be independent random points uniformly distributed in $K$. For $n \ge d+1$, their convex hull $P_n = \conv(X_1,\dots,X_n)$ is almost surely a $d$-dimensional simplicial polytope. Denote by $f_k(P_n)$ ($0 \le k \le d-1$) the number of $k$-dimensional faces of $P_n$.

Intuitively, adding more sample points should make $P_n$ more complex. On an individual realization, however, a new point $X_{n+1}$ can fall outside $P_n$ and absorb many existing vertices at once, causing $f_0(P_n)$ to drop sharply. It is therefore natural, though surprisingly subtle, to ask whether the \emph{expected} face numbers $\E[f_k(P_n)]$ are always increasing in $n$, for every convex body $K \subset \R^d$ and every $n \ge d+1$.

In the plane ($d=2$), Devillers et al.~\cite{DevillersEtAl2013} settled this completely, proving that $\E[f_0(P_n)] < \E[f_0(P_{n+1})]$ for all planar convex bodies and all $n \ge 3$. In higher dimensions, much less has been known. Devillers et al.~\cite{DevillersEtAl2013} observed that $\E[f_{d-1}(P_n)]$ is eventually increasing whenever it satisfies an asymptotic power law $An^c$ ($A,c>0$), which holds for bodies with $C^2$ boundary and strictly positive Gaussian curvature by classical results of B\'ar\'any~\cite{Barany1992} and Reitzner~\cite{Reitzner2005} (building on B\'ar\'any and Larman~\cite{BaranyLarman1988}). For all $n \ge d+1$, exact monotonicity of $\E[f_{d-1}(P_n)]$ was established for the Euclidean ball and Gaussian samples by Beermann and Reitzner~\cite{BeermannReitzner2017}, and extended to beta and beta-prime distributions by Bonnet et al.~\cite{BonnetEtAl2017}. On the other hand, closely related monotonicity questions can fail in low dimensions: Rademacher~\cite{Rademacher2012} showed that set-inclusion monotonicity of expected simplex volume fails for $d \ge 4$ ($n=d+1$), and Kunis, Reichenwallner, and Reitzner~\cite{KunisReichenwallnerReitzner2016} showed that it already fails in $\R^3$ for $n=4$. Whether $\E[f_k(P_n)]$ is non-decreasing for all $n \ge 4$ and every convex body $K \subset \R^3$ (including polytopes and bodies with flat or singular boundaries) was left open by Devillers et al.~\cite{DevillersEtAl2013}.

In this paper we answer the three-dimensional question in the affirmative, obtaining a strict lower bound depending only on $n$.

\begin{theorem}\label{thm:main}
Let $K \subset \R^3$ be a convex body, and let $X_1, X_2, \dots$ be independent points drawn uniformly from $K$. For every integer $n \ge 4$, the random polytope $P_n = \conv(X_1,\dots,X_n)$ is almost surely a $3$-dimensional simplicial polytope with $f_1(P_n) = 3f_0(P_n) - 6$ and $f_2(P_n) = 2f_0(P_n) - 4$, and
\begin{equation}\label{eq:main-bound}
  \E[f_0(P_{n+1})] - \E[f_0(P_n)] > \frac{n-1}{2^{n-2}} > 0.
\end{equation}
Equivalently, by Efron's identity,
\[
  (n+1)\E[\Vol_3(K \setminus P_n)] - n\E[\Vol_3(K \setminus P_{n-1})] > \frac{n-1}{2^{n-2}}\Vol_3(K) > 0,
\]
and $\E[f_k(P_n)] < \E[f_k(P_{n+1})]$ for every $k \in \{0,1,2\}$ and every $n \ge 4$.
\end{theorem}

\paragraph{Overview of the proof.}
The proof is elementary and self-contained, assuming only Euler's formula for simplicial $3$-polytopes~\cite{Ziegler1995}. In particular, we avoid smooth approximation, curvature assumptions, and the affine Blaschke--Petkantschin formula.

After normalizing $K$ to have unit volume and centroid $0$, we start in Section~\ref{sec:polytope} with Efron's identity~\cite{Efron1965} and a radial triangulation formula that expresses $\E[\Vol_3(P_n)]$ as an expectation of signed determinants over outward facets. In Section~\ref{sec:zonotope}, we bring in Dupin's $w$-centroid body $\cB_w(K)$ (see~\cite{Dupin1822,MeyerReisner1991,HuangSlomkaWerner2019}). Working directly with supporting hyperplanes, we show that its radial function is $C^1$ in $w$ even when $\partial K$ is nonsmooth. Lifting $N$ independent sample points to $\R^4$ and examining the resulting empirical zonotope (in the spirit of Koshevoy and Mosler~\cite{KoshevoyMosler1998}), we apply Fubini's theorem and let $N \to \infty$ to identify $\E[\Vol_3(P_n)]$ as a binomial moment of $w^3 \Vol_3(\cB_w(K))$. Because this rescaled volume is symmetric under $w \leftrightarrow 1-w$, we fold the forward difference in~\eqref{eq:main-bound} onto $w \in (0,1/2]$, integrate by parts, and reduce Theorem~\ref{thm:main} to the differential inequality
\[
  v_K(w) - wv_K'(w) < 1 \qquad \text{for all } w \in (0,1/2],
\]
where $v_K(w) = \Vol_3(\cB_w(K))$.

Writing both sides in radial coordinates reduces this bound to a pointwise inequality along each ray from the centroid. In Section~\ref{sec:cap}, we translate the boundary point $z_* \in \partial K$ on that ray to the origin and reflect $K$ to $\widehat{K} = z_* - K$; the inequality then takes the form of a cap bound governed by two linear functionals $U$ and $V$ (with $V \ge 0$ on $\widehat{K}$). Slicing $\widehat{K}$ along level sets of $U$ and coupling parallel slices by one-dimensional monotone rearrangement gives both the concavity of the square-root slice-area profile $f$ and a bilinear lower bound on the slice $V$-moment $M$. In Section~\ref{sec:proof}, we extract sharp cone-type bounds from the concavity of the cube-root cap volume $W_0^{1/3}$, average the slice coupling over the bulk to obtain a first-order differential inequality for the cumulative $V$-moment $N$, and compare $N$ with an explicit rational subsolution. Combining the bounds leaves a single elementary inequality in one variable, which contradicts three-term AM--GM.

\paragraph{Discovery and formal verification.}
The proof presented here was discovered using an experimental harness at Google built on Gemini 4 Carbon~\cite{Gemini4Carbon2026}, with minimal human steering; the author verified the mathematics and prepared the exposition. All definitions and results in the paper have also been formally checked in Lean~4 (\texttt{leanprover/lean4:v4.33.1}) against Mathlib (\texttt{v4.33.1}), using only the standard axioms (\texttt{propext}, \texttt{Classical.choice}, and \texttt{Quot.sound}), with no \texttt{sorry}, custom axioms, or \texttt{native\_decide}. The formalization archive is included with the arXiv submission (\texttt{anc/monotonicity\_3d\_lean.tar.gz}, documented in \texttt{anc/README.txt}) and builds cleanly across 125 Lean files (103 project files together with 22 vendored MIT-licensed polytope-Euler modules from \texttt{tangentproofs/eulers-gem}), verifying Theorem~\ref{thm:main} as \texttt{UL.T\_thm\_1\_1} in \texttt{UL/Final.lean} along with non-vacuity witnesses for all conditional statements (2,474 declarations replayed by an independent kernel check, audit digest \texttt{c48e8d9da3b88e88b1346485}).

\section{Preliminaries}

In $\R^d$ ($d \ge 1$), we write $\langle x, y\rangle$ for the Euclidean inner product, $\|x\| = \sqrt{\langle x, x\rangle}$, $\Sph^{d-1} := \{u \in \R^d : \|u\| = 1\}$, and $B(x,r) := \{y \in \R^d : \|y-x\| < r\}$. We denote the interior, boundary, and convex hull of $A \subset \R^d$ by $\intr(A)$, $\partial A$, and $\conv(A)$. For measures, $\Vol_d$ denotes $d$-dimensional Lebesgue measure ($\Vol_3$ in $\R^3$), $\Area_2$ planar Lebesgue measure, $\cH^1$ one-dimensional length, and $\cH^2$ spherical surface measure on $\Sph^2$.

\begin{definition}\label{def:convex-body}
A \emph{convex body} in $\R^3$ is a compact convex set $K \subset \R^3$ with $\intr(K) \neq \emptyset$. Its \emph{centroid} is
\[
  b_K := \frac{1}{\Vol_3(K)} \int_K x\,dx,
\]
and its \emph{support function} is $h_K(u) := \max_{x \in K}\langle x,u\rangle$ for $u \in \Sph^2$ (defined in the same way on $\Sph^{d-1}$ for any nonempty compact convex $L \subset \R^d$).
\end{definition}

\begin{definition}\label{def:random-polytope}
Let $K \subset \R^3$ be a convex body and $X_1, X_2, \dots \stackrel{\text{i.i.d.}}{\sim} \Unif(K)$. For $m \ge 1$, set $P_m := \conv(X_1,\dots,X_m)$ and define the \emph{normalized expected volume}
\[
  V_m(K) := \frac{\E[\Vol_3(P_m)]}{\Vol_3(K)},
\]
with $V_0(K) = V_1(K) = V_2(K) = V_3(K) = 0$. Let $f_k(P_m)$ ($0 \le k \le 2$) be the $k$-face counts, and for $n \ge 4$ set
\[
  \Delta_n(K) := \E[f_0(P_{n+1})] - \E[f_0(P_n)].
\]
\end{definition}

If $T(x) = Ax + z_0$ is an invertible affine map ($\det A \neq 0$), then $T(X_1),\dots,T(X_n)$ are uniform in $T(K)$ and $T(P_n)$ has the same face numbers and normalized volume as $P_n$. Thus $V_m(K)$, $\E[f_k(P_n)]$, and $\Delta_n(K)$ are affinely invariant.

For completeness, we collect a few standard facts from convex geometry that will be used repeatedly.

\begin{lemma}\label{lem:convex-basics}
Let $L \subset \R^d$ ($d \ge 1$) be a nonempty compact convex set.
\begin{enumerate}
\item[(i)] If $p \notin L$, then any minimizer $q \in L$ of $\|y-p\|^2$ satisfies $\langle p-q, y-q\rangle \le 0$ for all $y \in L$. Consequently, $x \in L$ if and only if $\langle x, u\rangle \le h_L(u)$ for every $u \in \Sph^{d-1}$, and every $p_0 \in \partial L$ admits an outward unit normal $\nu \in \Sph^{d-1}$ ($\langle y,\nu\rangle \le \langle p_0,\nu\rangle = h_L(\nu)$ for all $y \in L$).
\item[(ii)] If $\intr(L) \neq \emptyset$, then $\Vol_d(\partial L) = 0$, and every measurable subset $A \subseteq L$ of positive volume has its centroid $\bar{x}_A := \frac{1}{\Vol_d(A)}\int_A x\,dx$ in $\intr(L)$. When $d=3$ and $0 \in \intr(L)$, the radial function $\rho_L(e) := \max\{r > 0 : re \in L\}$ is positive and continuous on $\Sph^2$, satisfies $\rho_L(e)e \in \partial L$, and obeys
\begin{equation}\label{eq:radial-vol}
  \Vol_3(L) = \frac{1}{3} \int_{\Sph^2} \rho_L(e)^3\,d\cH^2(e).
\end{equation}
\item[(iii)] For any compact set $M \subset \R^3$, $\conv(M)$ is the image of $\bigl\{\alpha \in [0,1]^4 : \sum_{i=1}^4 \alpha_i = 1\bigr\} \times M^4$ under $(\alpha, p_1,\dots,p_4) \mapsto \sum_{i=1}^4 \alpha_i p_i$, and is therefore compact.
\end{enumerate}
\end{lemma}

\begin{proof}
(i) For $y \in L$ and $\theta \in (0,1)$, expanding $\|(1-\theta)q + \theta y - p\|^2 \ge \|q-p\|^2$, dividing by $\theta$, and sending $\theta \to 0^+$ gives $\langle p-q, y-q\rangle \le 0$. Setting $u := (p-q)/\|p-q\|$ yields $h_L(u) \le \langle q,u\rangle < \langle p,u\rangle$, which proves the support-function characterization. For $p_0 \in \partial L$, pick $p_k \notin L$ with $p_k \to p_0$ and let $q_k \in L$ minimize $\|y - p_k\|^2$; then $\|p_k - q_k\| \le \|p_k - p_0\| \to 0$, so $q_k \to p_0$, and any limit point of $(p_k - q_k)/\|p_k - q_k\|$ is an outward unit normal $\nu$ at $p_0$.

(ii) Choose a ball $B(z_0, r_0) \subseteq L$. For $\theta \in (0,1)$ and $x \in L$, convexity gives $(1-\theta)x + \theta B(z_0,r_0) \subseteq L$, so $z_0 + (1-\theta)(L-z_0) \subseteq \intr(L)$. Hence $\Vol_d(\partial L) \le (1-(1-\theta)^d)\Vol_d(L) \to 0$ as $\theta \to 0^+$. For measurable $A \subseteq L$ with $\Vol_d(A)>0$, part~(i) ensures $\bar{x}_A \in L$; if $\bar{x}_A \in \partial L$ with outward normal $\nu$, then $\langle x,\nu\rangle < h_L(\nu)$ on $\intr(L)$, which contradicts $\int_A (h_L(\nu) - \langle x,\nu\rangle)\,dx = 0$ since $\Vol_d(A \cap \intr(L)) = \Vol_d(A) > 0$.

Now assume $d=3$ and $B(0,r_0) \subseteq L \subseteq B(0,R_0)$. Then $\rho_L(e) \in [r_0, R_0]$, $\theta \rho_L(e)e \in \intr(L)$ for $\theta \in [0,1)$, and $\rho_L(e)e \in \partial L$. If $e_k \to e$ and a subsequence satisfies $\rho_L(e_{k_j}) \to \rho_*$, closedness of $L$ gives $\rho_* \le \rho_L(e)$, whereas $\theta \rho_L(e)e \in \intr(L)$ forces $\rho_* \ge \theta \rho_L(e)$ for every $\theta \in (0,1)$. Thus $\rho_* = \rho_L(e)$ and $\rho_L$ is continuous. Integrating in spherical coordinates $dx = r^2\,dr\,d\cH^2(e)$ yields~\eqref{eq:radial-vol}.

(iii) If $x = \sum_{i=1}^m \alpha_i p_i$ ($p_i \in M$, $\alpha_i > 0$, $\sum \alpha_i = 1$) has $m \ge 5$, the vectors $(1,p_1),\dots,(1,p_m) \in \R^4$ are linearly dependent, so there exist $\beta_i$ with $\sum \beta_i = 0$, $\sum \beta_i p_i = 0$, and at least one $\beta_i > 0$. Replacing $\alpha_i$ by $\alpha_i - t_* \beta_i$, where $t_* := \min\{\alpha_i/\beta_i : \beta_i > 0\}$, eliminates at least one term; induction reduces to $m \le 4$.
\end{proof}

\begin{definition}\label{def:dupin-body}
Let $K \subset \R^3$ be a convex body with $\Vol_3(K) = 1$. For $u \in \Sph^2$ and $t \in \R$, let
\[
  \cW(u,t) := \Vol_3\bigl(\{x \in K : \langle x, u\rangle \ge t\}\bigr).
\]
As we verify in Lemma~\ref{lem:dupin-reg}(i) below (applied to $K - b_K$, without circularity), the function $t \mapsto \cW(u,t)$ decreases continuously and strictly from $1$ to $0$ on $[-h_K(-u), h_K(u)]$. Therefore, each $w \in (0,1)$ determines a unique cut height $t(u,w) \in (-h_K(-u), h_K(u))$ such that the \emph{$w$-cap}
\[
  C(u,w) := \{x \in K : \langle x,u\rangle \ge t(u,w)\}
\]
has $\Vol_3(C(u,w)) = w$. Let
\[
  b(u,w) := \frac{1}{w}\int_{C(u,w)} x\,dx
\]
be its centroid. \emph{Dupin's $w$-centroid body} of $K$ is $\cB_w(K) := \conv\{b(u,w) : u \in \Sph^2\}$. We denote its volume by $v_K(w) := \Vol_3(\cB_w(K))$ and its rescaled volume by $q_K(w) := w^3 v_K(w)$.
\end{definition}

\section{Polytope Identities and Signed Facet Volume}\label{sec:polytope}

We begin by recording Efron's identity and expressing $V_n(K)$ as an expectation over random triples of sample points.

\begin{lemma}\label{lem:efron-facet}
Let $K \subset \R^3$ be a convex body and let $n \ge 4$.
\begin{enumerate}
\item[(i)] Almost surely, $(X_1,\dots,X_n)$ lies in the open set $\cG_n \subset (\R^3)^n$ of $n$-tuples with no four coplanar points. For every $(x_1,\dots,x_n) \in \cG_n$, the polytope $P = \conv(x_1,\dots,x_n)$ is $3$-dimensional and simplicial, with $f_1(P) = 3f_0(P) - 6$ and $f_2(P) = 2f_0(P) - 4$.
\item[(ii)] Efron's identity holds:
\[
  \E[f_0(P_n)] = n\bigl(1 - V_{n-1}(K)\bigr), \qquad \Delta_n(K) = 1 - (n+1)V_n(K) + n V_{n-1}(K).
\]
\item[(iii)] Assume $\Vol_3(K) = 1$. For non-collinear $x_1, x_2, x_3 \in \R^3$, set
\begin{align*}
  u(x_1,x_2,x_3) &:= \frac{(x_2 - x_1)\times(x_3 - x_1)}{\|(x_2 - x_1)\times(x_3 - x_1)\|} \in \Sph^2, \\
  W(x_1,x_2,x_3) &:= \cW\bigl(u(x_1,x_2,x_3),\langle x_1, u(x_1,x_2,x_3)\rangle\bigr).
\end{align*}
Then
\begin{equation}\label{eq:signed-facet}
  V_n(K) = \frac{1}{3}\binom{n}{3}\,\E\Bigl[\det(X_1,X_2,X_3)\bigl(1 - W(X_1,X_2,X_3)\bigr)^{n-3}\Bigr].
\end{equation}
\end{enumerate}
\end{lemma}

\begin{proof}
(i) By Fubini's theorem, coplanar quadruples form a null set in $(\R^3)^4$, so taking a union over all $\binom{n}{4}$ quadruples gives $\Prob[(X_1,\dots,X_n) \in \cG_n] = 1$. For any $(x_1,\dots,x_n) \in \cG_n$, $P$ has positive volume and triangular facets, so double counting incidences gives $2f_1(P) = 3f_2(P)$. Combining this with Euler's formula $f_0(P) - f_1(P) + f_2(P) = 2$ (see~\cite[Chapter~8]{Ziegler1995}) yields $f_2(P) = 2f_0(P) - 4$ and $f_1(P) = 3f_0(P) - 6$.

(ii) On $\cG_n$, $x_i$ is a vertex of $P$ if and only if $x_i \notin \conv(\{x_j\}_{j \neq i})$, so almost surely
\[
  f_0(P_n) = \sum_{i=1}^n \ind_{\{X_i \notin \conv(\{X_j\}_{j \neq i})\}}.
\]
Taking expectations gives Efron's identity~\cite{Efron1965}, and subtracting the identities for $n+1$ and $n$ gives $\Delta_n(K)$.

(iii) Fix $(x_1,\dots,x_n) \in \cG_n$, and let $\cF(P)$ be the set of outward-oriented facets of $P$, represented as cyclic triples $[a,b,c]$ of distinct indices such that $\langle x_m, u(x_a,x_b,x_c)\rangle < \langle x_a, u(x_a,x_b,x_c)\rangle$ for all $m \notin \{a,b,c\}$. Triangulating $P$ from any interior point $p \in \intr(P)$ gives
\[
  \Vol_3(P) = \frac{1}{6} \sum_{[a,b,c] \in \cF(P)} \det(x_a - p, x_b - p, x_c - p).
\]
Expanding the determinant yields
\[
  \det(x_a - p, x_b - p, x_c - p) = \det(x_a, x_b, x_c) - \langle p, (x_b - x_a)\times(x_c - x_a)\rangle,
\]
which is affine in $p$. Since the sum over $\cF(P)$ is constant on the nonempty open set $\intr(P)$, it is constant for all $p \in \R^3$, and in particular equals $\Vol_3(P)$ at $p = 0$. Each facet has three cyclic orderings, so
\[
  \Vol_3(P) = \frac{1}{18} \sum_{(i_1,i_2,i_3)\text{ distinct}} \det(x_{i_1}, x_{i_2}, x_{i_3})\,\ind_{\{\forall m \notin \{i_1,i_2,i_3\},\; \langle x_m, u(x_{i_1},x_{i_2},x_{i_3})\rangle < \langle x_{i_1}, u(x_{i_1},x_{i_2},x_{i_3})\rangle\}}.
\]
There are $6\binom{n}{3}$ ordered triples of distinct indices, all identically distributed. Taking expectations over $(X_1,\dots,X_n) \sim \Unif(K)^n$ and conditioning on $(X_1, X_2, X_3)$ gives~\eqref{eq:signed-facet}.
\end{proof}

From Lemma~\ref{lem:efron-facet}(i)--(ii), we have $\E[f_1(P_{n+1})] - \E[f_1(P_n)] = 3\Delta_n(K)$ and $\E[f_2(P_{n+1})] - \E[f_2(P_n)] = 2\Delta_n(K)$. By affine invariance, we may replace $K$ by $\Vol_3(K)^{-1/3}(K - b_K)$ and assume throughout the rest of the paper that $\Vol_3(K) = 1$ and $b_K = 0$ (so $0 \in \intr(K)$ by Lemma~\ref{lem:convex-basics}(ii)). Theorem~\ref{thm:main} then reduces to showing that $\Delta_n(K) > \frac{n-1}{2^{n-2}}$ for all $n \ge 4$.

\section{Lift-Zonotope Representation and Half-Range Folding}\label{sec:zonotope}

Throughout this section, $K \subset \R^3$ is an arbitrary convex body with $\Vol_3(K) = 1$ and $b_K = 0$. Fix radii $0 < r_0 < R_0$ such that $B(0,r_0) \subseteq K \subseteq B(0,R_0)$.

We first establish the regularity properties of $\cB_w(K)$ directly, without smoothing $\partial K$. Even when $K$ has flat faces or sharp edges, every boundary point of $\cB_w(K)$ has a unique outward normal, and the radial function of $\cB_w(K)$ is continuously differentiable in $w$.

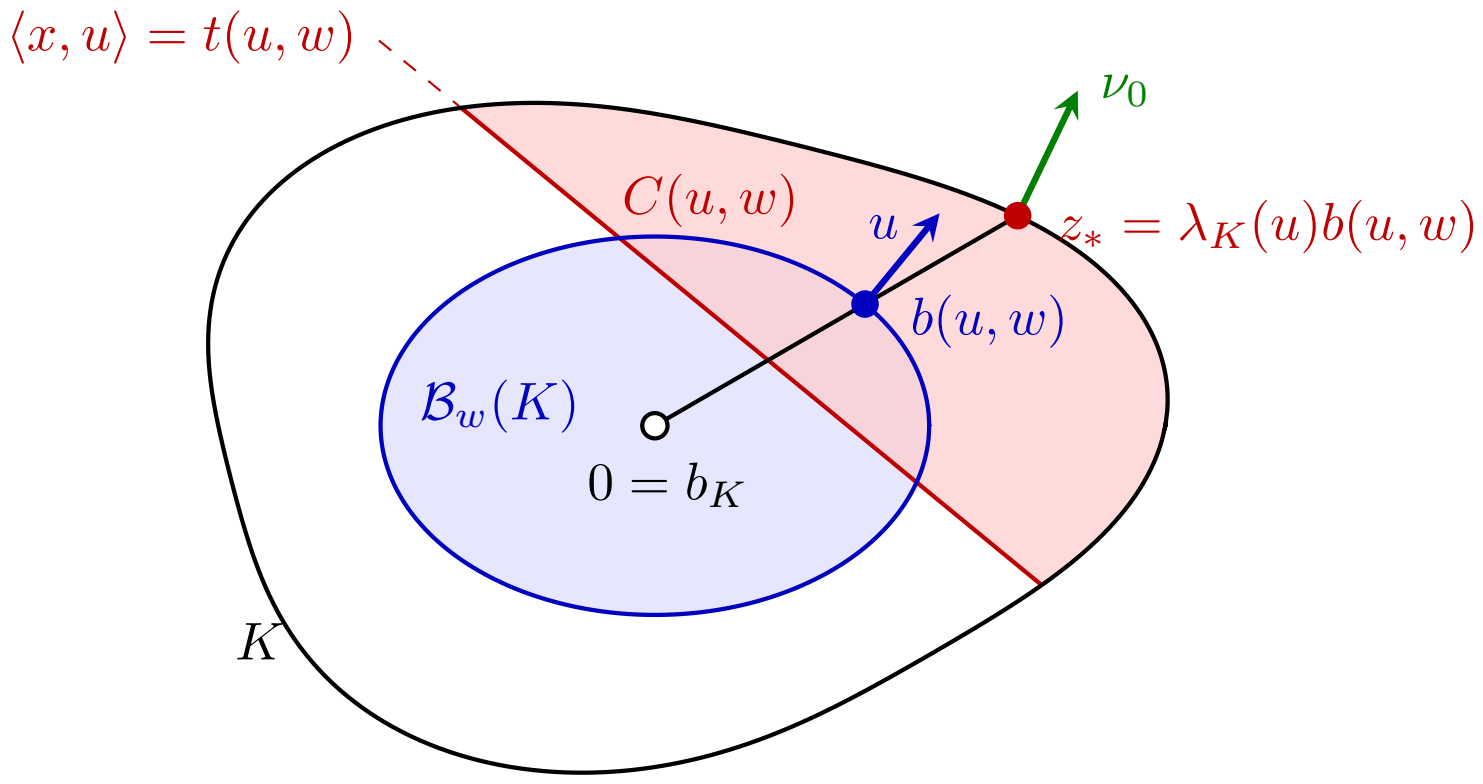
\begin{figure}[htbp]
\centering
\begin{tikzpicture}[scale=1.08]

  \fill[blue!10] plot[domain=0:360,samples=120,smooth cycle] ({1.68*cos(\x)},{1.1586*sin(\x)});

  \begin{scope}
    \clip plot[domain=0:360,samples=150,smooth cycle]
      ({2.9*(1+0.09*cos(3*\x-30))*cos(\x)},{2.0*(1+0.09*cos(3*\x-30))*sin(\x)});
    \fill[red!20,fill opacity=0.72]
      (-2.226,2.802) -- (3.178,-1.644) -- (5.0,1.0) -- (1.0,4.5) -- cycle;
    \draw[red!75!black,thick] (-1.187,1.947) -- (2.369,-0.976);
  \end{scope}

  \draw[red!75!black,dashed,thin] (-1.690,2.359) -- (-1.187,1.947);
  \node[red!75!black,anchor=east,font=\small] at (-1.70,2.38) {$\langle x, u\rangle = t(u,w)$};

  \draw[blue!75!black,thick] plot[domain=0:360,samples=120,smooth cycle] ({1.68*cos(\x)},{1.1586*sin(\x)});
  \draw[black,thick] plot[domain=0:360,samples=150,smooth cycle]
    ({2.9*(1+0.09*cos(3*\x-30))*cos(\x)},{2.0*(1+0.09*cos(3*\x-30))*sin(\x)});

  \draw[black,thick] (0,0) -- (2.222,1.286);

  \draw[->,>=stealth,blue!75!black,very thick] (1.287,0.745) -- ++(0.457,0.556)
    node[pos=0.60,above left,font=\small,inner sep=1.5pt] {$u$};

  \draw[->,>=stealth,green!50!black,very thick] (2.222,1.286) -- ++(0.368,0.766)
    node[right,font=\small] {$\nu_0$};

  \filldraw[fill=white,draw=black,thick] (0,0) circle (2.2pt);
  \node[anchor=north,font=\small] at (0.08,-0.10) {$0 = b_K$};

  \fill[blue!75!black] (1.287,0.745) circle (2.4pt);
  \node[blue!75!black,anchor=west,font=\small] at (1.44,0.64) {$b(u,w)$};

  \fill[red!75!black] (2.222,1.286) circle (2.4pt);
  \node[red!75!black,right,font=\small] at (2.34,1.22) {$z_* = \lambda_K(u)b(u,w)$};

  \node[red!75!black,font=\small] at (0.34,1.38) {$C(u,w)$};
  \node[blue!75!black,font=\small] at (-0.95,0.12) {$\cB_w(K)$};
  \node[black,font=\small] at (-2.42,-1.32) {$K$};
\end{tikzpicture}
\caption{Radial projection from $0 = b_K$ through $b(u,w) \in \partial\cB_w(K)$ to $z_* = \lambda_K(u)b(u,w) \in \partial K$, showing the $w$-cap $C(u,w)$ (which contains its centroid $b(u,w)$ strictly on the $\langle x,u\rangle > t(u,w)$ side of the cutting plane) and the outward unit normals $u$ at $b(u,w)$ and $\nu_0$ at $z_*$.}
\label{fig:radial}
\end{figure}

\begin{lemma}[Regularity and radial derivative of $\cB_w(K)$]\label{lem:dupin-reg}
For $K$ as above:
\begin{enumerate}
\item[(i)] For every $u \in \Sph^2$, the map $t \mapsto \cW(u,t)$ decreases continuously and strictly from $1$ to $0$ on $[-h_K(-u), h_K(u)]$. The maps $(u,w) \mapsto (t(u,w), b(u,w))$ are continuous on $\Sph^2 \times (0,1)$. For each $w \in (0,1)$, $\cB_w(K)$ is a convex body satisfying
\[
  0 \in \intr(\cB_w(K)) \subset \cB_w(K) \subset \intr(K), \qquad (1-w)\cB_{1-w}(K) = -w\cB_w(K),
\]
so in particular $q_K(1-w) = q_K(w)$. Its support function is given by
\begin{equation}\label{eq:support-Bw}
  h_{\cB_w(K)}(v) = \langle b(v,w), v\rangle = \frac{1}{w}\int_0^w t(v,s)\,ds > \max\{0, t(v,w)\} \qquad \forall v \in \Sph^2,
\end{equation}
with strict inequality $\langle b(u,w), v\rangle < h_{\cB_w(K)}(v)$ whenever $u \neq v$. In particular, $u \mapsto b(u,w)$ is a bijection from $\Sph^2$ onto $\partial\cB_w(K)$.
\item[(ii)] The functions $v_K$ and $q_K$ belong to $C^1((0,1))$. Set $\cQ_K(w) := v_K(w) - w v_K'(w) \in C((0,1))$, and for each $w \in (0,1)$ and $u \in \Sph^2$, define the radial stretching factor
\[
  \lambda_K(u) := \max\{\lambda > 0 : \lambda b(u,w) \in K\} > 1
\]
(suppressing the dependence on $w$; see Figure~\ref{fig:radial}). For each $e \in \Sph^2$, let $u_w(e) \in \Sph^2$ be the unique direction with $b(u_w(e), w) = \rho_{\cB_w(K)}(e)e$. Then every $w \in (0,1)$ satisfies
\begin{equation}\label{eq:1-minus-Q}
\begin{aligned}
  1 - \cQ_K(w) = \frac{1}{3}\int_{\Sph^2} \frac{\rho_{\cB_w(K)}(e)^3}{h_{\cB_w(K)}(u_w(e))}
  \Bigl[&\lambda_K(u_w(e))^3 h_{\cB_w(K)}(u_w(e)) \\
  &- \bigl(4h_{\cB_w(K)}(u_w(e)) - 3t(u_w(e), w)\bigr)\Bigr] d\cH^2(e).
\end{aligned}
\end{equation}
\end{enumerate}
\end{lemma}

\begin{proof}
(i) Since planes have $\Vol_3 = 0$, dominated convergence gives continuity of $\cW(u,\cdot)$. To check strict monotonicity, take $-h_K(-u) < t_1 < t_2 < h_K(u)$ and pick $x_\pm \in K$ with $\langle x_\pm, \pm u\rangle = h_K(\pm u)$. Let $y_m \in [x_-, x_+]$ satisfy $\langle y_m, u\rangle = t_m := \frac{t_1+t_2}{2}$, and choose $\theta \in (0,1)$ small enough that $\theta(r_0 + |t_m|) < \frac{t_2-t_1}{2}$. Then the open ball $(1-\theta)y_m + \theta B(0,r_0)$ lies in $K \cap \{x : t_1 < \langle x,u\rangle < t_2\}$, so $\cW(u,t_1) > \cW(u,t_2)$.

If $(u_k, w_k) \to (u_0, w_0)$ in $\Sph^2 \times (0,1)$ and a subsequence has $t(u_{k_j}, w_{k_j}) \to t_* \in [-R_0, R_0]$, dominated convergence away from the null plane $\{\langle x,u_0\rangle = t_*\}$ gives $\cW(u_0, t_*) = w_0$, forcing $t_* = t(u_0, w_0)$. Hence $t(u,w)$ is continuous on $\Sph^2 \times (0,1)$, and by dominated convergence so is $b(u,w)$.

By Lemma~\ref{lem:convex-basics}(ii)--(iii), $\cB_w(K)$ is compact and $b(u,w) \in \intr(K)$ for every $u$. If $\cB_w(K)$ touched $\partial K$ at some point $p$ with outward normal $\nu$ to $K$, then $\max_u \langle b(u,w), \nu\rangle \ge \langle p,\nu\rangle = h_K(\nu)$, contradicting $b(u,w) \in \intr(K)$. Thus $\cB_w(K) \subset \intr(K)$.

Next, fix distinct unit vectors $u, v \in \Sph^2$ ($\langle u,v\rangle < 1$) and $w \in (0,1)$. We claim that $\Vol_3(C(u,w) \triangle C(v,w)) > 0$. Suppose to the contrary that this symmetric difference has volume $0$, and define the open sets
\[
  U_\pm := \intr(K) \cap \{x : \pm(\langle x,u\rangle - t(u,w)) > 0\}, \qquad
  V_+ := \intr(K) \cap \{x : \langle x,v\rangle > t(v,w)\}.
\]
Both $U_+ \setminus C(v,w)$ and $U_- \cap V_+$ are open sets of volume $0$, hence empty; thus $\langle x,v\rangle \ge t(v,w)$ on $U_+$ and $\langle x,v\rangle \le t(v,w)$ on $U_-$. A segment in $\intr(K)$ joining a point of $U_-$ to a point of $U_+$ crosses $\{\langle x,u\rangle = t(u,w)\}$ at some $p_* \in \intr(K)$, around which we may fit a ball $B(p_*, \rho) \subseteq \intr(K)$. Taking $z := \frac{\rho}{3}(u-v)$, we have $p_* \pm z \in U_\pm$, so $\langle p_*+z, v\rangle \ge t(v,w) \ge \langle p_*-z, v\rangle$. Yet $\langle p_*+z, v\rangle - \langle p_*-z, v\rangle = -\frac{2\rho}{3}(1 - \langle u,v\rangle) < 0$, a contradiction.

Since both caps have volume $w$, it follows that $\Vol_3(C(v,w) \setminus C(u,w)) = \Vol_3(C(u,w) \setminus C(v,w)) > 0$. Comparing $\langle x,v\rangle$ against $t(v,w)$ on these two sets yields $\langle b(u,w), v\rangle < \langle b(v,w), v\rangle$, and therefore $h_{\cB_w(K)}(v) = \langle b(v,w), v\rangle$.

To derive the integral formula in~\eqref{eq:support-Bw}, fix $v \in \Sph^2$ and set $t_0 := t(v,w)$, $M := h_K(v)$. On $(0,w) \times (t_0, M)$ we have $\xi \le t(v,s) \iff s \le \cW(v,\xi)$, so Tonelli's theorem gives
\[
  w\bigl(\langle b(v,w), v\rangle - t_0\bigr)
  = \int_{C(v,w)} \int_{t_0}^M \ind_{\{\langle x,v\rangle \ge \xi\}}\,d\xi\,dx
  = \int_{t_0}^M \cW(v,\xi)\,d\xi
  = \int_0^w \bigl(t(v,s) - t_0\bigr)\,ds.
\]
Hence $h_{\cB_w(K)}(v) = \frac{1}{w}\int_0^w t(v,s)\,ds > t(v,w)$. Moreover, since $b_K = 0$,
\[
  0 = \int_K \langle x,v\rangle\,dx < w\langle b(v,w), v\rangle + (1-w)t(v,w) < \langle b(v,w), v\rangle,
\]
establishing~\eqref{eq:support-Bw}. Letting $r_w := \min_{\Sph^2} h_{\cB_w(K)} > 0$, Lemma~\ref{lem:convex-basics}(i) gives $B(0, r_w) \subseteq \cB_w(K)$, so $0 \in \intr(\cB_w(K))$.

Every point $b(v,w)$ lies on $\partial\cB_w(K)$ with outward normal $v$. Conversely, any $p \in \partial\cB_w(K)$ admits an outward unit normal $v$ and can be written as $p = \sum_{i=1}^4 \alpha_i b(u_i, w)$ by Lemma~\ref{lem:convex-basics}(iii); the equality $\langle p,v\rangle = h_{\cB_w(K)}(v)$ combined with $\langle b(u,w), v\rangle < h_{\cB_w(K)}(v)$ for $u \neq v$ forces $p = b(v,w)$. Thus $u \mapsto b(u,w)$ is a bijection onto $\partial\cB_w(K)$. Finally, $w b(u,w) + (1-w) b(-u, 1-w) = \int_K x\,dx = 0$ gives $(1-w)\cB_{1-w}(K) = -w\cB_w(K)$, and taking volumes yields $q_K(1-w) = q_K(w)$.

(ii) Write $\rho_e(w) := \rho_{\cB_w(K)}(e)$. By Lemma~\ref{lem:convex-basics}(ii) and part~(i), $\rho_e(w)e = b(u_w(e), w)$ for a unique $u_w(e) \in \Sph^2$, with $\rho_e(w)\langle e, u_w(e)\rangle = h_{\cB_w(K)}(u_w(e)) > 0$. On any compact interval $[w_-, w_+] \subset (0,1)$, $\rho_e(w)$ lies between $\min_{\Sph^2 \times [w_-, w_+]} h_{\cB_s(K)} > 0$ and $R_0$. A standard compactness argument, using the uniqueness of $b(\cdot, w_0)$ on $\partial\cB_{w_0}(K)$, shows that $(\rho_e(w), u_w(e))$ is continuous on $\Sph^2 \times (0,1)$.

Now fix $e \in \Sph^2$ and distinct $w, w_0 \in (0,1)$, and abbreviate $u_0 := u_{w_0}(e)$ and $u := u_w(e)$. Because $\rho_e(w)\langle e, u_0\rangle \le h_{\cB_w(K)}(u_0)$ and $\rho_e(w_0)\langle e, u\rangle \le h_{\cB_{w_0}(K)}(u)$, subtracting the equalities at $w_0$ and $w$ squeezes $\rho_e(w) - \rho_e(w_0)$ from both sides:
\[
  \frac{h_{\cB_w(K)}(u) - h_{\cB_{w_0}(K)}(u)}{\langle e, u\rangle}
  \le \rho_e(w) - \rho_e(w_0)
  \le \frac{h_{\cB_w(K)}(u_0) - h_{\cB_{w_0}(K)}(u_0)}{\langle e, u_0\rangle}.
\]
For any fixed $v \in \Sph^2$, formula~\eqref{eq:support-Bw} shows that $s \mapsto h_{\cB_s(K)}(v) = \frac{1}{s}\int_0^s t(v,\xi)\,d\xi$ is $C^1$ on $(0,1)$ with derivative $\partial_s h_{\cB_s(K)}(v) = \bigl(t(v,s) - h_{\cB_s(K)}(v)\bigr)/s$, which is jointly continuous in $(v,s)$. Dividing the two-sided inequality by $w - w_0$ (reversing signs when $w < w_0$), applying the mean value theorem to both numerators, and letting $w \to w_0$ (where $u \to u_0$ and $\langle e, u_0\rangle = h_{\cB_{w_0}(K)}(u_0)/\rho_e(w_0)$), we obtain
\[
  \frac{\partial \rho_e}{\partial w}(w_0) = \rho_e(w_0)\,\frac{t(u_0, w_0) - h_{\cB_{w_0}(K)}(u_0)}{w_0\,h_{\cB_{w_0}(K)}(u_0)},
\]
which is continuous on $\Sph^2 \times (0,1)$.

Since $\partial_w(\rho_e(w)^3)$ is uniformly bounded on $\Sph^2 \times [w_-, w_+]$, we may differentiate $v_K(w) = \frac{1}{3}\int_{\Sph^2}\rho_e(w)^3\,d\cH^2(e)$ under the integral sign. This shows $v_K, q_K \in C^1((0,1))$ and gives
\[
  \cQ_K(w) = v_K(w) - w v_K'(w) = \frac{1}{3}\int_{\Sph^2} \rho_e(w)^3\,\frac{4h_{\cB_w(K)}(u_w(e)) - 3t(u_w(e), w)}{h_{\cB_w(K)}(u_w(e))}\,d\cH^2(e).
\]
Subtracting this expression from $1 = \Vol_3(K) = \frac{1}{3}\int_{\Sph^2}\rho_K(e)^3\,d\cH^2(e)$ and substituting $\rho_K(e) = \lambda_K(u_w(e))\rho_e(w)$ gives~\eqref{eq:1-minus-Q}.
\end{proof}

Next, we relate $V_n(K)$ to the rescaled centroid-body volume $q_K(w)$. Consider the $4$-dimensional zonotope $Z_N$ generated by $N$ independent lifted samples $(1, X_i)/N$. Integrating a power of the first coordinate over $Z_N$ in two ways, first slice by slice in $w$ and then between the upper and lower boundaries over $\R^3$, links the empirical centroid bodies directly to the signed facet-volume formula~\eqref{eq:signed-facet}.

\begin{proposition}[Lift-zonotope formula for $V_n(K)$]\label{prop:lift-zonotope}
For $K$ as above and every integer $n \ge 4$,
\begin{equation}\label{eq:Vn-qK}
  V_n(K) = 4\binom{n}{4} \int_0^1 (1-w)^{n-4} q_K(w)\,dw.
\end{equation}
\end{proposition}

\begin{proof}
For $N \ge 4$, let $\cG_N^* \subset (\R^3)^N$ be the set of $N$-tuples $(x_1,\dots,x_N)$ with no four coplanar points and $\det(x_{i_1}, x_{i_2}, x_{i_3}) \neq 0$ for all $1 \le i_1 < i_2 < i_3 \le N$. Since planes have measure zero, $\Prob[(X_1,\dots,X_N) \in \cG_N^*] = 1$.

Fix $(x_1,\dots,x_N) \in \cG_N^*$, set $v_i := \frac{1}{N}(1, x_i) \in \R^4$, and let $\Pi(w,z) := z$ be the projection onto $\R^3$. Define the zonotope, its projection, and its $w$-slices by
\[
  Z_N := \left\{\sum_{i=1}^N c_i v_i : c \in [0,1]^N\right\}, \qquad
  D_N := \Pi(Z_N) \subset \R^3, \qquad
  S_N(w) := \{z \in \R^3 : (w,z) \in Z_N\}.
\]
The projection $D_N$ contains the parallelepiped $\frac{1}{N}\{s_1 x_1 + s_2 x_2 + s_3 x_3 : s \in [0,1]^3\}$, whose volume is $N^{-3}|\det(x_1,x_2,x_3)| > 0$; thus $\intr(D_N) \neq \emptyset$ and $\Vol_3(\partial D_N) = 0$ by Lemma~\ref{lem:convex-basics}(ii). For each $z \in D_N$, the vertical fiber $\{w : (w,z) \in Z_N\}$ is a compact interval $[z_0^-(z), z_0^+(z)]$. Its superlevel and sublevel sets $\Pi(Z_N \cap ([\alpha, 1] \times \R^3))$ and $\Pi(Z_N \cap ([0, \alpha] \times \R^3))$ are compact, so $z_0^\pm$ are Borel measurable. Taking $G(w) := -(1-w)^{n-3}$, Fubini's theorem on $\R \times \R^3$ yields
\[
  (n-3)\int_0^1 (1-w)^{n-4}\Vol_3(S_N(w))\,dw
  = \int_{Z_N} G'(w)\,dw\,dz
  = \int_{D_N} \bigl(G(z_0^+(z)) - G(z_0^-(z))\bigr)\,dz.
\]

We now describe the upper and lower boundaries $z_0^\pm$ in terms of facets of $Z_N$. Let $\cT_N$ be the set of $\frac{1}{3}N(N-1)(N-2)$ cyclic triples $\triangle = [i_1, i_2, i_3]$ of distinct indices in $\{1,\dots,N\}$. For $\triangle \in \cT_N$, set $I_\triangle := \{i_1, i_2, i_3\}$, $u_\triangle := u(x_{i_1}, x_{i_2}, x_{i_3}) \in \Sph^2$,
\[
  t_\triangle := \langle x_{i_1}, u_\triangle\rangle = \frac{\det(x_{i_1}, x_{i_2}, x_{i_3})}{\|(x_{i_2}-x_{i_1})\times(x_{i_3}-x_{i_1})\|} \neq 0,
  \qquad \nu_\triangle := (-t_\triangle, u_\triangle) \in \R^4.
\]
Because $(x_1,\dots,x_N) \in \cG_N^*$, the inner product $\langle \nu_\triangle, v_j\rangle = \frac{1}{N}(\langle x_j, u_\triangle\rangle - t_\triangle)$ vanishes if and only if $j \in I_\triangle$. Hence the face $F_\triangle := \arg\max_{q \in Z_N}\langle \nu_\triangle, q\rangle$ is the $3$-dimensional parallelepiped
\[
  F_\triangle = \sigma_\triangle + \{s_1 v_{i_1} + s_2 v_{i_2} + s_3 v_{i_3} : s \in [0,1]^3\},
  \qquad \sigma_\triangle := \sum_{j \notin I_\triangle : \langle x_j, u_\triangle\rangle > t_\triangle} v_j.
\]
For any $(w,z) \in F_\triangle$ and $(w',z) \in Z_N$, the inequality $(-t_\triangle)(w'-w) = \langle \nu_\triangle, (w'-w, 0)\rangle \le 0$ forces $w = z_0^+(z)$ when $t_\triangle < 0$, and $w = z_0^-(z)$ when $t_\triangle > 0$.

If two distinct triples $\triangle, \triangle' \in \cT_N$ both have $t_\triangle < 0$ and $t_{\triangle'} < 0$, then $I_\triangle \neq I_{\triangle'}$ (the opposite cyclic orientation on $I_\triangle$ has $-t_\triangle > 0$). Any $z \in \Pi(F_\triangle) \cap \Pi(F_{\triangle'})$ lifts to $q = (z_0^+(z), z) \in F_\triangle \cap F_{\triangle'}$. In any representation $q = \sum c_j v_j$, maximizing against both $\nu_\triangle$ and $\nu_{\triangle'}$ fixes $c_j \in \{0,1\}$ for all $j \notin I_\triangle \cap I_{\triangle'}$; since $|I_\triangle \cap I_{\triangle'}| \le 2$, the overlap $\Pi(F_\triangle) \cap \Pi(F_{\triangle'})$ lies in a plane of dimension at most $2$ and has volume $0$.

Conversely, almost every $z \in \intr(D_N)$ belongs to some $\Pi(F_\triangle)$ with $t_\triangle < 0$. To see this, fix $z \in \intr(D_N)$ with $B(z,\rho) \subseteq D_N$, put $p_0 := (z_0^+(z), z) \in Z_N$ and $p_k := (z_0^+(z) + k^{-1}, z) \notin Z_N$, and let $y_k = (y_{k,0}, \bar{y}_k) \in Z_N$ minimize $\|y - p_k\|^2$. By Lemma~\ref{lem:convex-basics}(i) in $\R^4$, $\langle p_k - y_k, y - y_k\rangle \le 0$ for all $y \in Z_N$; evaluating at $y = p_0$ yields
\[
  k^{-1}\bigl(z_0^+(z) + k^{-1} - y_{k,0}\bigr) = \langle p_k - y_k, p_k - p_0\rangle \ge \|p_k - y_k\|^2 > 0.
\]
Since $\|p_k - y_k\| \le \|p_k - p_0\| = k^{-1} \to 0$, a convergent subsequence of $(p_k - y_k)/\|p_k - y_k\|$ gives an outward unit normal $\nu = (\nu_0, \bar{\nu}) \in \Sph^3$ to $Z_N$ at $p_0$ with $\nu_0 \ge 0$. Here $\nu_0 = 0$ is impossible, because $z + \frac{\rho}{2}\bar{\nu} \in D_N$ would give a point of $Z_N$ with strictly larger $\nu$-inner product than $p_0$; hence $\nu_0 > 0$. Setting $I(\nu) := \{j : \langle \nu, v_j\rangle = 0\}$, we have $I(\nu) = \emptyset$ if $\bar{\nu} = 0$, while if $\bar{\nu} \neq 0$ then $\{x : \nu_0 + \langle \bar{\nu}, x\rangle = 0\}$ is a plane and so $|I(\nu)| \le 3$. Maximizing $\langle \nu, \cdot\rangle$ fixes $c_j \in \{0,1\}$ for $j \notin I(\nu)$, so points with $|I(\nu)| \le 2$ fall into a finite union of planes of volume $0$. When $|I(\nu)| = 3$, we have $\nu = \|\bar{\nu}\|\nu_\triangle$ for a unique $\triangle$ with $t_\triangle = -\nu_0/\|\bar{\nu}\| < 0$, placing $z \in \Pi(F_\triangle)$. The lower boundary $z_0^-$ is covered symmetrically by those $\triangle$ with $t_\triangle > 0$.

Parametrizing each $\Pi(F_\triangle)$ by $s \in [0,1]^3$ introduces the Jacobian $N^{-3}|\det(x_{i_1}, x_{i_2}, x_{i_3})|$. Since $\sgn\det(x_{i_1}, x_{i_2}, x_{i_3}) = \sgn t_\triangle$, this sign matches that of $\mp G(w) = \pm(1-w)^{n-3}$ on both the upper and lower boundaries. Writing $B_\triangle := \sum_{j \notin I_\triangle} \ind_{\{\langle x_j, u_\triangle\rangle > t_\triangle\}}$, we arrive at the finite-sample identity
\begin{equation}\label{eq:zonotope-finite}
\begin{aligned}
  (n-3)&\int_0^1 (1-w)^{n-4}\Vol_3(S_N(w))\,dw \\
  &= \sum_{\triangle=[i_1,i_2,i_3]\in\cT_N} \frac{\det(x_{i_1}, x_{i_2}, x_{i_3})}{N^3}
    \int_{[0,1]^3} \left(1 - \frac{B_\triangle + s_1 + s_2 + s_3}{N}\right)^{n-3} ds.
\end{aligned}
\end{equation}

We now take expectations over $(X_1,\dots,X_N) \sim \Unif(K)^N$ and let $N \to \infty$. On the left-hand side of~\eqref{eq:zonotope-finite}, the continuous map $(c,x) \mapsto \bigl(\frac{1}{N}\sum c_i, \frac{1}{N}\sum c_i x_i, x\bigr)$ has compact image in $[0,1] \times \overline{B(0,R_0)} \times K^N$ whose $(w,x)$-slice is $\{w\} \times S_N(w) \times \{x\}$, so Tonelli's theorem allows us to interchange $\E$ and $\int_0^1 dw$.

On the right-hand side, all $|\cT_N|$ summands have the same expectation as $\triangle = [1,2,3]$. Conditioned on $(X_1,X_2,X_3)$ with $W := W(X_1,X_2,X_3)$, we have $B := B_{[1,2,3]} \sim \Binomial(N-3, W)$. Since $w \mapsto (1-w)^{n-3}$ is $(n-3)$-Lipschitz on $[0,1]$, writing $\frac{B+s_1+s_2+s_3}{N} - W = \frac{B-(N-3)W}{N} + \frac{s_1+s_2+s_3-3W}{N}$ and applying Cauchy--Schwarz gives
\[
  \E\!\left[\left|\left(1 - \frac{B+s_1+s_2+s_3}{N}\right)^{n-3} - (1-W)^{n-3}\right| \,\middle|\, X_1, X_2, X_3\right]
  \le (n-3)\left(\frac{1}{2\sqrt{N}} + \frac{3}{N}\right) \to 0.
\]
Since $|\det(X_1,X_2,X_3)| \le R_0^3$ and $|\cT_N|/N^3 \to 1/3$, the expected right-hand side converges to $\frac{1}{3}\E[\det(X_1,X_2,X_3)(1-W)^{n-3}] = V_n(K)/\binom{n}{3}$ by Lemma~\ref{lem:efron-facet}(iii).

On the left-hand side, fix $w \in (0,1)$ and set $E_w := w\cB_w(K)$, so $B(0, wr_w) \subseteq E_w \subseteq B(0,R_0)$. Every point $z = \frac{1}{N}\sum_{i=1}^N c_i X_i \in S_N(w)$ satisfies $z/w \in K$, whence $S_N(w) \subseteq wK \subseteq B(0,R_0)$ and $0 \le \Vol_3(S_N(w)) \le w^3 \le 1$. Fix $u \in \Sph^2$, and write $t := t(u,w)$, $C := C(u,w)$, and $\widehat{W}_N := \frac{1}{N}\sum_{i=1}^N \ind_C(X_i)$. For any $c \in [0,1]^N$ with $\frac{1}{N}\sum c_i = w$,
\[
  \frac{1}{N}\sum_{i=1}^N c_i \langle X_i, u\rangle \le wt + \frac{1}{N}\sum_{i=1}^N (\langle X_i, u\rangle - t)_+,
\]
where $a_+ := \max\{a,0\}$. For a lower bound on $h_{S_N(w)}(u)$, choose $c_i := \frac{w}{\widehat{W}_N}\ind_C(X_i)$ when $\widehat{W}_N \ge w$, and $c_i := \ind_C(X_i) + \frac{w-\widehat{W}_N}{1-\widehat{W}_N}\ind_{K\setminus C}(X_i)$ when $\widehat{W}_N < w$; in both cases,
\[
  h_{S_N(w)}(u) \ge \frac{1}{N}\sum_{i=1}^N \ind_C(X_i)\langle X_i, u\rangle - R_0|\widehat{W}_N - w|.
\]
Both empirical sums $wt + \frac{1}{N}\sum(\langle X_i,u\rangle - t)_+$ and $\frac{1}{N}\sum \ind_C(X_i)\langle X_i,u\rangle$ have mean $\int_C \langle x,u\rangle\,dx = h_{E_w}(u)$ and variance $O(N^{-1})$, while $\E[|\widehat{W}_N - w|^2] = w(1-w)/N \to 0$. Thus $h_{S_N(w)}(u) \to h_{E_w}(u)$ in probability for each $u \in \Sph^2$.

Given $\varepsilon \in (0,1/2)$, cover $\Sph^2$ by finitely many balls $B\bigl(u_m, \frac{\varepsilon w r_w}{4R_0}\bigr)$. Since $h_{S_N(w)}$ and $h_{E_w}$ are $R_0$-Lipschitz and $h_{E_w} \ge w r_w$, we have $(1-\varepsilon)h_{E_w} \le h_{S_N(w)} \le (1+\varepsilon)h_{E_w}$ uniformly on $\Sph^2$ with probability tending to $1$. By Lemma~\ref{lem:convex-basics}(i), this gives $(1-\varepsilon)E_w \subseteq S_N(w) \subseteq (1+\varepsilon)E_w$, and since $0 \le \Vol_3(S_N(w)) \le 1$, it follows that $\E[\Vol_3(S_N(w))] \to \Vol_3(E_w) = q_K(w)$. Applying dominated convergence on $(0,1)$ yields $(n-3)\int_0^1 (1-w)^{n-4}q_K(w)\,dw = V_n(K)/\binom{n}{3}$, which is~\eqref{eq:Vn-qK}.
\end{proof}

We now exploit the symmetry $q_K(1-w) = q_K(w)$ to fold the integral in~\eqref{eq:Vn-qK} onto $(0,1/2]$ and integrate by parts. As it turns out, the resulting weight $\kappa_n(w)$ is strictly positive on $(0,1/2]$ for every $n \ge 4$, reducing the theorem to the inequality $\cQ_K(w) < 1$.

\begin{proposition}[Reduction to $\cQ_K(w) < 1$]\label{prop:half-range}
For $K$ as above, suppose $\cQ_K(w) < 1$ for all $w \in (0,1/2]$. Then for every integer $n \ge 4$,
\begin{equation}\label{eq:half-range-delta}
\begin{aligned}
  \Delta_n(K) &= \frac{n-1}{2^{n-2}}
  + \frac{(n-1)(n-2)(n-3)}{3\cdot 2^n}\bigl(1 - \cQ_K(1/2)\bigr) \\
  &\quad + 4\binom{n}{4}\int_0^{1/2}\kappa_n(w)\bigl(1 - \cQ_K(w)\bigr)\,dw
  > \frac{n-1}{2^{n-2}},
\end{aligned}
\end{equation}
where $\kappa_n(w) := w^3(1-w)^{n-4} + w^{n-1} - \frac{n-4}{n}w^{n-2} > 0$ on $(0,1/2]$.
\end{proposition}

\begin{proof}
Folding~\eqref{eq:Vn-qK} onto $(0,1/2]$ via $q_K(1-w) = q_K(w)$ gives
\[
  V_m(K) = 4\binom{m}{4}\int_0^{1/2}\bigl((1-w)^{m-4} + w^{m-4}\bigr)q_K(w)\,dw \qquad (m \ge 4).
\]
To integrate by parts against $\frac{d}{dw}(w^{-1}v_K(w)) = -w^{-2}\cQ_K(w)$, set
\[
  G_n(w) := w^2\kappa_n(w) = w^5(1-w)^{n-4} + w^{n+1} - \frac{n-4}{n}w^n.
\]
For $n = 4$, we have $G_4'(w) = 10w^4$ and $V_3(K) = 0$. For $n \ge 5$, differentiating and using $w^5(1-w)^{n-5} = w^4(1-w)^{n-5} - w^4(1-w)^{n-4}$ gives
\[
  G_n'(w) = w^4\Bigl[(n+1)\bigl((1-w)^{n-4} + w^{n-4}\bigr) - (n-4)\bigl((1-w)^{n-5} + w^{n-5}\bigr)\Bigr].
\]
Since $w^{-4}q_K(w) = w^{-1}v_K(w)$ and $n\binom{n-1}{4} = (n-4)\binom{n}{4}$, both cases yield
\[
  (n+1)V_n(K) - n V_{n-1}(K) = 4\binom{n}{4}\int_0^{1/2} G_n'(w)\,\frac{v_K(w)}{w}\,dw.
\]

At the right endpoint $w = 1/2$, we have $G_n(1/2) = \frac{1}{n\cdot 2^{n-2}}$. Differentiating $q_K(1-w) = q_K(w)$ at $w = 1/2$ gives $q_K'(1/2) = 0$, whence $v_K'(1/2) = -6v_K(1/2)$ and $\cQ_K(1/2) = 4v_K(1/2)$. Integrating by parts on $[\varepsilon, 1/2]$ therefore yields
\begin{align*}
  \int_\varepsilon^{1/2} G_n'(w)\,\frac{v_K(w)}{w}\,dw
  &= \frac{\cQ_K(1/2)}{n\cdot 2^{n-1}} - G_n(\varepsilon)\,\frac{v_K(\varepsilon)}{\varepsilon} \\
  &\quad + \int_\varepsilon^{1/2} \kappa_n(w)\,dw - \int_\varepsilon^{1/2} \kappa_n(w)\bigl(1 - \cQ_K(w)\bigr)\,dw.
\end{align*}
We have $\kappa_4(w) = 2w^3 > 0$, and for $n \ge 5$ we can rewrite
\[
  \kappa_n(w) = w^3(1-w)\bigl((1-w)^{n-5} - w^{n-5}\bigr) + \frac{4}{n}w^{n-2} > 0 \qquad \text{on } (0,1/2].
\]
Thus $\kappa_n(1 - \cQ_K) > 0$. Since $0 \le v_K \le 1$, we have $G_n(\varepsilon)\varepsilon^{-1}v_K(\varepsilon) = O(\varepsilon^4) \to 0$ and $G_n'(w)w^{-1}v_K(w) = O(w^3)$. Letting $\varepsilon \to 0^+$ by monotone convergence gives
\[
  \Delta_n(K) = 1 - 4\binom{n}{4}\left[\frac{\cQ_K(1/2)}{n\cdot 2^{n-1}} + \int_0^{1/2}\kappa_n(w)\,dw - \int_0^{1/2}\kappa_n(w)\bigl(1-\cQ_K(w)\bigr)\,dw\right].
\]

To evaluate the constant term, observe that three integrations by parts give
\[
  \frac{1}{4\binom{n}{4}} = \int_0^1 w^3(1-w)^{n-4}\,dw = \int_0^{1/2}\bigl(w^3(1-w)^{n-4} + w^{n-4}(1-w)^3\bigr)\,dw.
\]
Subtracting $\frac{1}{n\cdot 2^{n-1}} + \int_0^{1/2}\kappa_n(w)\,dw$ leaves
\begin{align*}
  \frac{1}{4\binom{n}{4}} - \frac{1}{n\cdot 2^{n-1}} &- \int_0^{1/2}\kappa_n(w)\,dw \\
  &= \int_0^{1/2}\left(w^{n-4} - 3w^{n-3} + \frac{4(n-1)}{n}w^{n-2} - 2w^{n-1}\right)dw - \frac{1}{n\cdot 2^{n-1}} \\
  &= \frac{1}{2^{n-3}}\left(\frac{1}{n-3} - \frac{3}{2(n-2)} + \frac{1}{2n}\right)
  = \frac{3}{2^{n-3}\,n(n-2)(n-3)}.
\end{align*}
Multiplying through by $4\binom{n}{4} = \frac{1}{6}n(n-1)(n-2)(n-3)$ produces $\frac{n-1}{2^{n-2}}$ and the boundary coefficient in~\eqref{eq:half-range-delta}.
\end{proof}

\section{Cap Reformulation and Slice Coupling}\label{sec:cap}

Combining Lemma~\ref{lem:dupin-reg}(ii) and Proposition~\ref{prop:half-range}, Theorem~\ref{thm:main} follows once we prove that for every convex body $K \subset \R^3$ with $\Vol_3(K) = 1$ and $b_K = 0$, every $w \in (0,1/2]$, and every $u \in \Sph^2$,
\begin{equation}\label{eq:pointwise-cond}
  \lambda_K(u)^3 h_{\cB_w(K)}(u) > 4 h_{\cB_w(K)}(u) - 3 t(u,w).
\end{equation}

To analyze~\eqref{eq:pointwise-cond}, we translate the boundary point $z_* = \lambda_K(u)b(u,w) \in \partial K$ to the origin and reflect, setting $\widehat{K} = z_* - K$. The supporting hyperplane to $K$ at $z_*$ then supplies a second linear functional $V$ that is nonnegative on $\widehat{K}$ and shares the same averages as $U$ on both $\widehat{K}$ and the cap $\widehat{C}$.

\begin{proposition}[Cap reformulation]\label{prop:two-func}
Fix $K$, $w \in (0,1/2]$, and $u \in \Sph^2$ as above. Set $z_* := \lambda_K(u)b(u,w) \in \partial K$, $\widehat{K} := z_* - K$, and $\widehat{C} := z_* - C(u,w)$. Define
\[
  \delta := 1 - \lambda_K(u)^{-1} \in (0,1), \qquad
  x := 1 - \delta = \lambda_K(u)^{-1} \in (0,1), \qquad
  \tau := 1 - \frac{t(u,w)}{\lambda_K(u)h_{\cB_w(K)}(u)}.
\]
Then there exist nonzero linear functionals $U, V : \R^3 \to \R$ such that:
\begin{enumerate}
\item[(i)] $\Vol_3(\widehat{K}) = 1$, $0 \in \partial\widehat{K}$, $V \ge 0$ on $\widehat{K}$, and $\int_{\widehat{K}} U(y)\,dy = \int_{\widehat{K}} V(y)\,dy = 1$.
\item[(ii)] $\widehat{C} = \{y \in \widehat{K} : U(y) \le \tau\}$ has $\Vol_3(\widehat{C}) = w \in (0,1/2]$ and $\frac{1}{w}\int_{\widehat{C}} U(y)\,dy = \frac{1}{w}\int_{\widehat{C}} V(y)\,dy = \delta$.
\item[(iii)] Inequality~\eqref{eq:pointwise-cond} is equivalent to
\begin{equation}\label{eq:tau-g3}
  \tau < g_3(\delta) := \delta + \frac{1 - x^3}{3x^2}.
\end{equation}
\end{enumerate}
\end{proposition}

\begin{proof}
By Lemma~\ref{lem:dupin-reg}, $L_0 := \langle z_*, u\rangle = \lambda_K(u)h_{\cB_w(K)}(u) > 0$. Since $b_{\widehat{K}} = z_* \in \intr(\widehat{K})$ and $b_{\widehat{C}} = z_* - b(u,w) = \delta z_*$, defining $U(y) := \langle y,u\rangle/L_0$ gives $U(b_{\widehat{K}}) = 1$, $U(b_{\widehat{C}}) = \delta$, and $\widehat{C} = \{y \in \widehat{K} : U(y) \le \tau\}$. By Lemma~\ref{lem:convex-basics}(i), $z_* \in \partial K$ admits an outward unit normal $\nu_0 \in \Sph^2$ to $K$, and $\langle z_*, \nu_0\rangle = h_K(\nu_0) > 0$ because $0 \in \intr(K)$. Setting $V(y) := \langle y, \nu_0\rangle / \langle z_*, \nu_0\rangle$ gives $V \ge 0$ on $\widehat{K}$, $V(b_{\widehat{K}}) = 1$, and $V(b_{\widehat{C}}) = \delta$. Finally, dividing~\eqref{eq:pointwise-cond} by $L_0$ yields $x^{-2} > 4x - 3(1-\tau)$, which rearranges to~\eqref{eq:tau-g3}.
\end{proof}

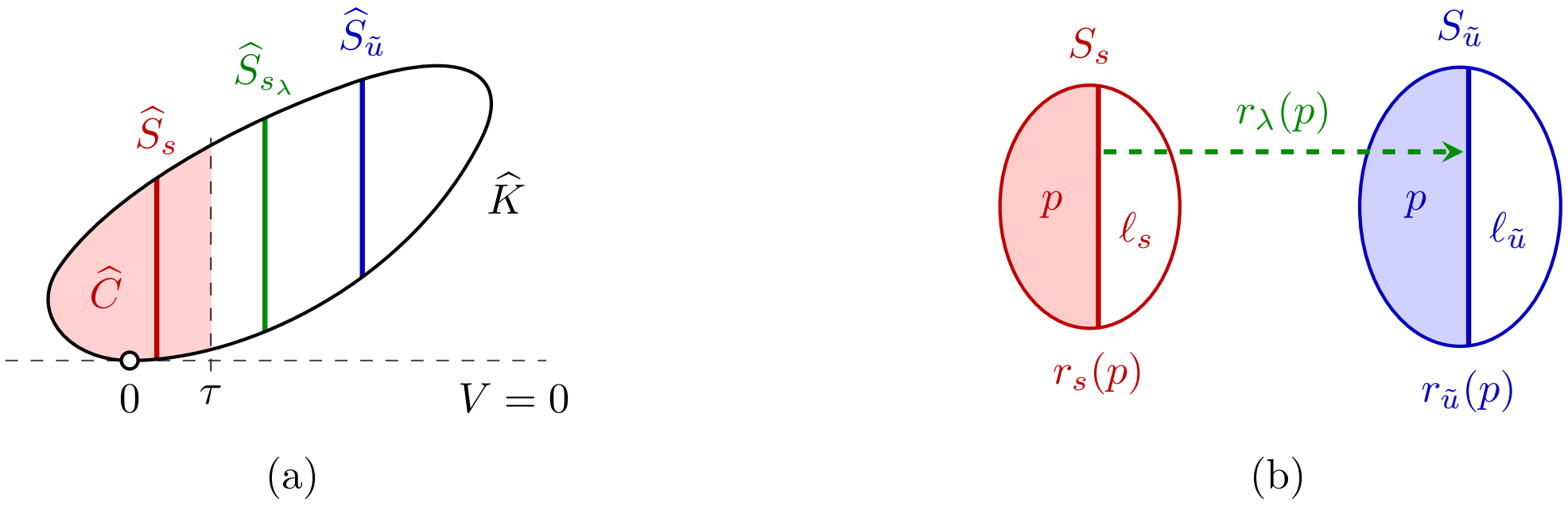
\begin{figure}[htbp]
\centering
\begin{subfigure}[b]{0.47\textwidth}
\centering
\begin{tikzpicture}[scale=0.90]
  \draw[dashed,black!70] (-1.15,0) -- (3.85,0);
  \node[below,font=\small] at (3.55,-0.06) {$V = 0$};

  \def\Khatpath{(0,0) .. controls (1.1,0) and (2.6,0.75) .. (3.25,2.05)
                .. controls (3.55,2.65) and (3.1,2.9) .. (2.15,2.6)
                .. controls (0.95,2.2) and (-0.25,1.5) .. (-0.68,0.82)
                .. controls (-0.92,0.42) and (-0.55,0) .. (0,0)}

  \begin{scope}
    \clip \Khatpath;
    \fill[red!18] (-1.2,-0.2) rectangle (0.75,3.2);
    \draw[red!75!black,very thick] (0.25,-0.2) -- (0.25,3.2);
    \draw[green!55!black,very thick] (1.25,-0.2) -- (1.25,3.2);
    \draw[blue!75!black,very thick] (2.15,-0.2) -- (2.15,3.2);
  \end{scope}

  \draw[dashed,black!80] (0.75,-0.10) -- (0.75,2.06);
  \node[below,font=\small] at (0.75,-0.08) {$\tau$};

  \draw[black,thick] \Khatpath;

  \filldraw[fill=white,draw=black,thick] (0,0) circle (2.2pt);
  \node[below,font=\small] at (0,-0.08) {$0$};

  \node[red!75!black,font=\small] at (-0.22,0.68) {$\widehat{C}$};
  \node[red!75!black,above,font=\small] at (0.25,1.76) {$\widehat{S}_s$};
  \node[green!50!black,above,font=\small] at (1.25,2.31) {$\widehat{S}_{s_\lambda}$};
  \node[blue!75!black,above,font=\small] at (2.15,2.67) {$\widehat{S}_{\tilde{u}}$};
  \node[black,font=\small] at (3.48,1.55) {$\widehat{K}$};
\end{tikzpicture}
\caption{}
\end{subfigure}
\hfill
\begin{subfigure}[b]{0.50\textwidth}
\centering
\begin{tikzpicture}[scale=0.88]
  \begin{scope}
    \clip (0,0) ellipse (0.85 and 1.15);
    \fill[red!20] (-1.0,-1.3) rectangle (0.08,1.3);
    \draw[red!75!black,very thick] (0.08,-1.3) -- (0.08,1.3);
  \end{scope}
  \draw[red!75!black,thick] (0,0) ellipse (0.85 and 1.15);
  \node[red!75!black,above,font=\small] at (0,1.20) {$S_s$};
  \node[red!75!black,font=\small] at (-0.36,0.02) {$p$};
  \node[red!75!black,right,font=\small] at (0.12,-0.22) {$\ell_s$};
  \node[red!75!black,below,font=\small] at (0.08,-1.22) {$r_s(p)$};

  \begin{scope}
    \clip (3.5,0) ellipse (0.95 and 1.32);
    \fill[blue!18] (2.4,-1.5) rectangle (3.58,1.5);
    \draw[blue!75!black,very thick] (3.58,-1.5) -- (3.58,1.5);
  \end{scope}
  \draw[blue!75!black,thick] (3.5,0) ellipse (0.95 and 1.32);
  \node[blue!75!black,above,font=\small] at (3.5,1.37) {$S_{\tilde{u}}$};
  \node[blue!75!black,font=\small] at (3.08,0.02) {$p$};
  \node[blue!75!black,right,font=\small] at (3.62,-0.22) {$\ell_{\tilde{u}}$};
  \node[blue!75!black,below,font=\small] at (3.58,-1.39) {$r_{\tilde{u}}(p)$};

  \draw[->,>=stealth,green!55!black,dashed,very thick] (0.13,0.52) -- (3.53,0.52)
    node[midway,above,font=\small] {$r_\lambda(p)$};
\end{tikzpicture}
\caption{}
\end{subfigure}
\caption{(a)~Projection of $\widehat{K}$ onto the $(U,V)$-plane above $V=0$, showing the cap $\widehat{C}$, a cap slice $\widehat{S}_s$ ($s \le \tau$), a bulk slice $\widehat{S}_{\tilde{u}}$ ($\tilde{u} > \tau$), and the interpolated slice $\widehat{S}_{s_\lambda}$ ($s_\lambda = (1-\lambda)s + \lambda\tilde{u}$). (b)~One-dimensional monotone rearrangement $r_\lambda(p) = (1-\lambda)r_s(p) + \lambda r_{\tilde{u}}(p)$ in orthogonal $(r,z)$ slice coordinates (Lemma~\ref{lem:coupling}), matching vertical chords of scaled lengths $\ell_s, \ell_{\tilde{u}}$ at area quantile $p \in (0,1)$.}
\label{fig:slicing}
\end{figure}

We keep $\widehat{K}, \widehat{C}, U, V, L_0, \tau, \delta, w$ from Proposition~\ref{prop:two-func}, and write $u_{\min} := \min_{\widehat{K}} U$ and $u_{\max} := \max_{\widehat{K}} U$. Since $\Vol_3(\widehat{C}) = w \in (0,1)$, we have $u_{\min} < \tau < u_{\max}$, and because $U < \tau$ on the nonempty open set $\intr(\widehat{K}) \cap \{U < \tau\}$, we also have $\delta = \frac{1}{w}\int_{\widehat{C}} U(y)\,dy < \tau$.

Now choose an orthonormal frame adapted to both $U$ and $V$: pick a unit vector $e_2 \in u^\perp \cap \ker V$ (which exists since $\dim u^\perp = \dim \ker V = 2$), and then pick a unit vector $e_1 \in u^\perp \cap e_2^\perp$ with $V(e_1) \ge 0$. In coordinates $y = L_0\xi u + r e_1 + z e_2$ (with $dy = L_0\,d\xi\,dr\,dz$), we have $U(y) = \xi$ and $V(y) = c_0\xi + c_1 r \ge 0$ on $\widehat{K}$, where $c_0 := L_0 V(u)$ and $c_1 := V(e_1) \ge 0$. This choice handles both $U = V$ ($c_1 = 0$) and $U \not\parallel V$ ($c_1 > 0$) uniformly.

For each $\xi \in (u_{\min}, u_{\max})$, define the slice $S_\xi := \{(r,z) \in \R^2 : L_0\xi u + r e_1 + z e_2 \in \widehat{K}\}$ (isometric to $\widehat{S}_\xi := \widehat{K} \cap \{U = \xi\}$), together with its root-area profile and $V$-moment:
\[
  f(\xi) := \sqrt{L_0\Area_2(S_\xi)}, \qquad
  M(\xi) := L_0 \iint_{S_\xi} (c_0\xi + c_1 r)\,dr\,dz \ge 0, \qquad
  m(\xi) := \frac{M(\xi)}{f(\xi)^2} \ge 0.
\]
Choosing $y_\pm \in \widehat{K}$ with $U(y_-) = u_{\min}$, $U(y_+) = u_{\max}$ and a ball $B(y_0, \rho_0) \subseteq \widehat{K}$, for small $\theta \in (0,1)$ some $y' \in [y_-, y_+]$ satisfies $U((1-\theta)y' + \theta y_0) = \xi$, placing a disk of radius $\theta \rho_0$ inside $\widehat{S}_\xi$; hence $f(\xi) > 0$ throughout $(u_{\min}, u_{\max})$. By Fubini's theorem, the conditions of Proposition~\ref{prop:two-func} translate to
\begin{equation}\label{eq:moments}
\begin{aligned}
  \int_{u_{\min}}^\tau f(\xi)^2\,d\xi &= w, &
  \int_{u_{\min}}^{u_{\max}} f(\xi)^2\,d\xi &= 1, \\
  \int_{u_{\min}}^\tau \xi f(\xi)^2\,d\xi &= \int_{u_{\min}}^\tau M(\xi)\,d\xi = w\delta, &
  \int_{u_{\min}}^{u_{\max}} \xi f(\xi)^2\,d\xi &= \int_{u_{\min}}^{u_{\max}} M(\xi)\,d\xi = 1.
\end{aligned}
\end{equation}

By coupling two parallel slices $S_{s_0}$ and $S_{s_1}$ via their one-dimensional quantile maps in the $r$-direction, we obtain simultaneously the Brunn--Minkowski concavity of $f$ and a bilinear lower bound for $M$.

\begin{lemma}[Slicing and monotone rearrangement]\label{lem:coupling}
The function $f$ is positive and concave on $(u_{\min}, u_{\max})$, and $M$ is nonnegative and continuous on $(u_{\min}, u_{\max})$. Moreover, for all $s_0, s_1 \in (u_{\min}, u_{\max})$ and $\lambda \in (0,1)$, setting $s_\lambda := (1-\lambda)s_0 + \lambda s_1$, we have
\begin{equation}\label{eq:bilinear-M}
  M(s_\lambda) \ge \bigl((1-\lambda)f(s_0) + \lambda f(s_1)\bigr)^2 \bigl((1-\lambda)m(s_0) + \lambda m(s_1)\bigr).
\end{equation}
\end{lemma}

\begin{proof}
Fix $\xi \in (u_{\min}, u_{\max})$. Since $S_\xi \subset \R^2$ is compact, convex, and of positive area, its $r$-projection $[r_{\min}(\xi), r_{\max}(\xi)]$ is non-degenerate ($r_{\min}(\xi) < r_{\max}(\xi)$). For each $r$, let $\ell_\xi(r) := L_0\cH^1(\{z : (r,z) \in S_\xi\}) \ge 0$ be the scaled length of the vertical chord at $r$. Convexity of $S_\xi$ makes $\ell_\xi$ concave on $[r_{\min}(\xi), r_{\max}(\xi)]$. If $\ell_\xi$ vanished at an interior point, concavity and nonnegativity would force $\ell_\xi \equiv 0$, contradicting $\int_{r_{\min}(\xi)}^{r_{\max}(\xi)}\ell_\xi(r)\,dr = f(\xi)^2 > 0$. Thus $\ell_\xi$ is positive and continuous on $(r_{\min}(\xi), r_{\max}(\xi))$.

Consequently, the cumulative area fraction $r \mapsto f(\xi)^{-2}\int_{r_{\min}(\xi)}^r \ell_\xi(\tilde{r})\,d\tilde{r}$ is a $C^1$ diffeomorphism onto $(0,1)$. Its inverse $r_\xi \in C^1((0,1))$ satisfies $r_\xi'(p) = f(\xi)^2/\ell_\xi(r_\xi(p)) > 0$. Writing $v_\xi(p) := c_0\xi + c_1 r_\xi(p) \ge 0$, the substitution $r = r_\xi(p)$ gives $\int_0^1 v_\xi(p)\,dp = m(\xi)$.

Now fix $s_0, s_1 \in (u_{\min}, u_{\max})$ and $\lambda \in (0,1)$, and define the interpolated coordinate $r_\lambda(p) := (1-\lambda)r_{s_0}(p) + \lambda r_{s_1}(p)$ (Figure~\ref{fig:slicing}). Then $r_\lambda \in C^1((0,1))$ increases strictly into $(r_{\min}(s_\lambda), r_{\max}(s_\lambda))$, and convexity of $\widehat{K}$ gives
\[
  \ell_{s_\lambda}(r_\lambda(p)) \ge (1-\lambda)\ell_{s_0}(r_{s_0}(p)) + \lambda \ell_{s_1}(r_{s_1}(p)).
\]
Multiplying by
\[
  r_\lambda'(p) = (1-\lambda)\frac{f(s_0)^2}{\ell_{s_0}(r_{s_0}(p))} + \lambda\frac{f(s_1)^2}{\ell_{s_1}(r_{s_1}(p))} > 0
\]
and applying AM--GM to the cross terms yields
\[
  \ell_{s_\lambda}(r_\lambda(p))\,r_\lambda'(p) \ge \bigl((1-\lambda)f(s_0) + \lambda f(s_1)\bigr)^2 \qquad \forall p \in (0,1).
\]
Note also that $c_0 s_\lambda + c_1 r_\lambda(p) = (1-\lambda)v_{s_0}(p) + \lambda v_{s_1}(p) \ge 0$. Changing variables $r = r_\lambda(p)$ on $[a,b] \subset (0,1)$ and letting $a \to 0^+$, $b \to 1^-$ by monotone convergence yields both $f(s_\lambda) \ge (1-\lambda)f(s_0) + \lambda f(s_1)$ (concavity of $f$) and~\eqref{eq:bilinear-M}.

Finally, to check continuity of $M$ at $s_0 \in (u_{\min}, u_{\max})$, choose $u_{\min} < a_- < s_0 < a_+ < u_{\max}$. From~\eqref{eq:bilinear-M} we have the weaker bound $M((1-\lambda)t_0 + \lambda t_1) \ge (1-\lambda)^3 M(t_0)$. For $s \in (s_0, a_+)$, writing $s = (1-\lambda)s_0 + \lambda a_+$ with $\lambda = \frac{s-s_0}{a_+-s_0}$ and $s_0 = (1-\mu)s + \mu a_-$ with $\mu = \frac{s-s_0}{s-a_-}$ traps $M(s)$ between $(1-\lambda)^3 M(s_0)$ and $(1-\mu)^{-3} M(s_0)$. Letting $s \to s_0^+$ (and arguing symmetrically for $s \to s_0^-$) shows that $M$ is continuous at $s_0$.
\end{proof}

\section{Cone Bounds, Subsolution, and Proof of Theorem~\ref{thm:main}}\label{sec:proof}

Keeping the setup of Section~\ref{sec:cap}, we introduce a few shorthand quantities:
\[
  q := (1-w)^{1/3} \in [2^{-1/3}, 1), \qquad \eta := \tau - \delta > 0, \qquad \gamma := \frac{1-w\delta}{1-w},
\]
\[
  M_{\mathrm{cap}} := \sup_{\xi \in (u_{\min},\tau]} f(\xi), \qquad
  \bar{f}_{\mathrm{bulk}} := \frac{1}{1-w}\int_\tau^{u_{\max}} f(\xi)^3\,d\xi,
\]
together with the cumulative volume $W_0(s) := \int_{u_{\min}}^s f(\xi)^2\,d\xi$ on $[u_{\min}, u_{\max}]$ and its integral $W_1(s) := \int_{u_{\min}}^s W_0(\xi)\,d\xi$ on $[u_{\min}, \tau]$. From~\eqref{eq:moments},
\[
  (1-w)(\gamma - \tau) = \int_\tau^{u_{\max}} (\xi - \tau)f(\xi)^2\,d\xi > 0,
\]
so $\gamma > \tau$ and $\gamma > 1 > 0$.

Our next lemma extracts three sharp bounds from the concavity of $f$. Geometrically, $g(s) = W_0(s)^{1/3}$ is the cube root of the cap volume, so its concavity is a one-dimensional form of Brunn's theorem; notice that equality holds in both~(ii) and~(iii) when $\widehat{K}$ is a cone with apex at $u_{\min}$ (where $f$ is linear).

\begin{lemma}[Concavity of the cube-root cap volume]\label{lem:homothetic}
The profile $f$ is continuous on $(u_{\min}, u_{\max})$ with $M_{\mathrm{cap}} < \infty$. The functions $g(s) := W_0(s)^{1/3}$ and $b(s) := (1-W_0(s))^{1/3}$ are concave on $[u_{\min}, u_{\max}]$ and $C^1$ on $(u_{\min}, u_{\max})$. Furthermore:
\begin{enumerate}
\item[(i)] $\bar{f}_{\mathrm{bulk}} \ge \frac{3}{4}q M_{\mathrm{cap}}$;
\item[(ii)] the ratio $\theta(s) := W_1(s)/W_0(s) \in C^1((u_{\min}, \tau])$ satisfies $\theta(\tau) = \eta$ and $\theta'(s) \ge \frac{1}{4}$ on $(u_{\min}, \tau]$;
\item[(iii)] $x/\eta \ge 3(1-w^{1/3})/w^{1/3}$.
\end{enumerate}
\end{lemma}

\begin{proof}
Concavity of $f$ on $(u_{\min}, u_{\max})$ implies that its secant slopes are non-increasing:
\[
  \frac{f(t_2) - f(t_1)}{t_2 - t_1} \ge \frac{f(t_4) - f(t_3)}{t_4 - t_3}
\]
whenever $t_1 \le t_3$, $t_2 \le t_4$, $t_1 < t_2$, and $t_3 < t_4$. In particular, $f$ is locally Lipschitz and hence continuous. Fixing any $s_1 \in (\tau, u_{\max})$, we have $\frac{f(\tau)-f(\xi)}{\tau-\xi} \ge \frac{f(s_1)-f(\tau)}{s_1-\tau}$ for all $\xi \in (u_{\min}, \tau)$, which bounds $M_{\mathrm{cap}} \le f(\tau) + \frac{|f(s_1)-f(\tau)|}{s_1-\tau}(\tau - u_{\min}) < \infty$. Applying the same secant bound with a reference point in $(u_{\min}, \tau)$ shows that $f$ is bounded on $(\tau, u_{\max})$ as well, so $\bar{f}_{\mathrm{bulk}} < \infty$.

It follows that $g = W_0^{1/3} \in C([u_{\min}, u_{\max}]) \cap C^1((u_{\min}, u_{\max}))$, with $g(u_{\min}) = 0$, $g(\tau) = w^{1/3}$, $g(u_{\max}) = 1$, and
\[
  g'(s) = \frac{f(s)^2}{3g(s)^2} = \frac{1}{3}\left(\frac{f(s)^3}{W_0(s)}\right)^{2/3} > 0.
\]
To prove $g$ is concave, fix $u_{\min} < \xi_1 < \xi_2 < u_{\max}$; we need to show $W_0(\xi_1)/f(\xi_1)^3 \le W_0(\xi_2)/f(\xi_2)^3$. If $f(\xi_2) \le f(\xi_1)$, this is immediate since $W_0(\xi_1) < W_0(\xi_2)$. Suppose instead that $f(\xi_2) > f(\xi_1)$, and set $\rho := f(\xi_1)/f(\xi_2) \in (0,1)$ and $T(t) := \xi_2 - (\xi_1 - t)/\rho$. For any $t \in (u_{\min}, \xi_1)$, concavity of $f$ at $\xi_1 \in (t,\xi_2)$ together with $f(t) > 0$ gives $f(\xi_1) > \frac{\xi_1 - t}{\xi_2 - t}f(\xi_2)$, which means $t < T(t) < \xi_2$. Applying secant-slope monotonicity to the pairs $(t, \xi_1)$ and $(T(t), \xi_2)$ yields
\[
  \frac{f(\xi_2) - f(T(t))}{(\xi_1 - t)/\rho} = \frac{f(\xi_2) - f(T(t))}{\xi_2 - T(t)} \le \frac{f(\xi_1) - f(t)}{\xi_1 - t}.
\]
Since $\rho f(\xi_2) = f(\xi_1)$, this simplifies to $f(T(t)) \ge \rho^{-1} f(t)$. Substituting $s = T(t)$ (with $ds = \rho^{-1}dt$ and $T((u_{\min}, \xi_1)) \subseteq (u_{\min}, \xi_2)$), we find
\[
  W_0(\xi_2) \ge \int_{T(u_{\min})}^{\xi_2} f(s)^2\,ds
  = \frac{1}{\rho}\int_{u_{\min}}^{\xi_1} f(T(t))^2\,dt
  \ge \frac{1}{\rho^3}\int_{u_{\min}}^{\xi_1} f(t)^2\,dt
  = \frac{f(\xi_2)^3}{f(\xi_1)^3} W_0(\xi_1).
\]
Hence $g'$ is non-increasing and $g$ is concave on $[u_{\min}, u_{\max}]$. Applying the same argument to the reversed profile $\tilde{f}(s) := f(u_{\max} + u_{\min} - s)$ shows that $b(s) = (1 - W_0(s))^{1/3}$ is concave on $[u_{\min}, u_{\max}]$ and $C^1$ on $(u_{\min}, u_{\max})$, with $-b'(s) = f(s)^2/(3b(s)^2)$ non-decreasing.

(i) For any $s \in (u_{\min}, \tau]$ and $\xi \in [\tau, u_{\max})$, monotonicity of $-b'$ and $b(s) \le 1$ give
\[
  \frac{f(\xi)^2}{3b(\xi)^2} = -b'(\xi) \ge -b'(s) = \frac{f(s)^2}{3b(s)^2} \ge \frac{1}{3}f(s)^2.
\]
Taking the supremum over $s$ yields $f(\xi) \ge M_{\mathrm{cap}} b(\xi)$. Writing $f(\xi)^2\,d\xi = -3b(\xi)^2 b'(\xi)\,d\xi$ and integrating on $[\tau, R]$ as $R \to u_{\max}^-$ gives
\[
  \bar{f}_{\mathrm{bulk}} \ge \frac{3 M_{\mathrm{cap}}}{4(1-w)}\,b(\tau)^4 = \frac{3}{4} q M_{\mathrm{cap}}.
\]

(ii) Integrating by parts on $[r,s]$ and letting $r \to u_{\min}^+$ gives $W_1(s) = \int_{u_{\min}}^s (s-\xi)f(\xi)^2\,d\xi$, so $W_1(\tau) = w\eta$ and $\theta(\tau) = \eta$. For $s \in (u_{\min}, \tau]$, concavity of $g$ implies $g(\xi) \le g(s) - g'(s)(s-\xi)$ on $[u_{\min}, s]$. Evaluating at $\xi = u_{\min}$ (where $g = 0$) shows that $s_0 := s - g(s)/g'(s) \le u_{\min}$, and therefore
\[
  W_1(s) = \int_{u_{\min}}^s g(\xi)^3\,d\xi
  \le \int_{s_0}^s \bigl(g(s) - g'(s)(s-\xi)\bigr)^3\,d\xi
  = \frac{g(s)^4}{4g'(s)} = \frac{3W_0(s)^2}{4f(s)^2}.
\]
Differentiating $\theta = W_1/W_0$ then yields $\theta'(s) = 1 - W_1(s)f(s)^2/W_0(s)^2 \ge \frac{1}{4}$.

(iii) Integrating by parts on $[\tau, R]$ and sending $R \to u_{\max}^-$ gives $(1-w)(\gamma - \tau) = \int_\tau^{u_{\max}} (1 - W_0(\xi))\,d\xi$. Concavity of $g$ provides the tangent upper bound $g(\xi) \le w^{1/3} + g'(\tau)(\xi - \tau)$ on $[\tau, u_{\max}]$. Since $g(u_{\max}) = 1$, the point $\xi_* := \tau + (1 - w^{1/3})/g'(\tau)$ satisfies $\xi_* \le u_{\max}$. Substituting $r = w^{1/3} + g'(\tau)(\xi - \tau)$ on $[\tau, \xi_*]$, we obtain
\[
  (1-w)(\gamma - \tau)
  \ge \int_\tau^{\xi_*}\!\Bigl(1 - \bigl(w^{1/3} + g'(\tau)(\xi-\tau)\bigr)^3\Bigr)d\xi
  = \frac{1}{g'(\tau)}\int_{w^{1/3}}^1 (1-r^3)\,dr
  = \frac{3 - 4w^{1/3} + w^{4/3}}{4g'(\tau)}.
\]
From part~(ii) at $s = \tau$, we know $w\eta = W_1(\tau) \le w^{4/3}/(4g'(\tau))$, so $(4g'(\tau))^{-1} \ge \eta/w^{1/3}$. Substituting this into the identity $x = 1-\delta = (1-w)\eta + (1-w)(\gamma - \tau)$ yields
\[
  \frac{x}{\eta} \ge (1-w) + w^{-1/3}(3 - 4w^{1/3} + w^{4/3}) = \frac{3(1 - w^{1/3})}{w^{1/3}}. \qedhere
\]
\end{proof}

We now turn to the slice $V$-moment $M$. Rather than differentiating $M$ directly (which may not be smooth), we integrate the difference quotient of $M(\xi_\lambda) - M(\xi)$ over $[r,s]$, send $\lambda \to 0^+$, and average over bulk slices $\tilde{u} \in (\tau, u_{\max})$. This yields a first-order differential inequality for the cumulative $V$-moment $N(s) = \int_{u_{\min}}^s M(\xi)\,d\xi$, which we bound from below using an explicit subsolution.

\begin{lemma}[Bound on the cumulative $V$-moment]\label{lem:subsolution}
We have
\begin{equation}\label{eq:subsol-bound}
  \frac{\gamma}{\delta} - \frac{\gamma - \tau}{\eta} < 4 - \frac{6}{5}q.
\end{equation}
\end{lemma}

\begin{proof}
Fix $u_{\min} < r < s \le \tau < \tilde{u} < u_{\max}$. For $\lambda \in (0,1)$, set $\xi_\lambda := (1-\lambda)\xi + \lambda\tilde{u}$, $r_\lambda := r + \lambda(\tilde{u}-r)$, and $s_\lambda := s + \lambda(\tilde{u}-s)$. Changing variables $t = \xi_\lambda$ ($dt = (1-\lambda)\,d\xi$) gives
\[
  \frac{1}{\lambda}\int_r^s \bigl(M(\xi_\lambda) - M(\xi)\bigr)\,d\xi
  = \frac{1}{1-\lambda}\left[\int_r^s M(t)\,dt + \frac{1}{\lambda}\int_s^{s_\lambda} M(t)\,dt - \frac{1}{\lambda}\int_r^{r_\lambda} M(t)\,dt\right].
\]
On the other hand, expanding the right-hand side of~\eqref{eq:bilinear-M} around $\lambda = 0$ uniformly for $\xi \in [r,s]$ (where $f, M, m$ are continuous and $f > 0$) produces a constant $C$ independent of $\lambda \in (0,1)$ such that
\[
  \frac{1}{\lambda}\bigl(M(\xi_\lambda) - M(\xi)\bigr)
  \ge \left(2\frac{f(\tilde{u})}{f(\xi)} - 3\right)M(\xi) + f(\xi)^2 m(\tilde{u}) - C\lambda.
\]
Integrating over $[r,s]$ and letting $\lambda \to 0^+$ (using continuity of $M$ at $r$ and $s$), then discarding the nonpositive term $-(\tilde{u}-r)M(r)$ and using $f(\xi) \le M_{\mathrm{cap}}$ with $M(\xi) \ge 0$, we obtain
\[
  (\tilde{u} - s)M(s) + \left(4 - 2\frac{f(\tilde{u})}{M_{\mathrm{cap}}}\right)\int_r^s M(\xi)\,d\xi
  \ge m(\tilde{u})\int_r^s f(\xi)^2\,d\xi.
\]

Define $N(s) := \int_{u_{\min}}^s M(\xi)\,d\xi$, so $N \in C([u_{\min}, \tau]) \cap C^1((u_{\min}, \tau])$ with $N(u_{\min}) = 0$, $N(\tau) = w\delta$, and $N' = M$. Letting $r \to u_{\min}^+$, multiplying by $f(\tilde{u})^2/(1-w)$, integrating over $\tilde{u} \in (\tau, u_{\max})$ via~\eqref{eq:moments}, and applying Lemma~\ref{lem:homothetic}(i) yields
\begin{equation}\label{eq:ode-N}
  Y(s)N'(s) + \alpha N(s) \ge \gamma W_0(s) \qquad \forall s \in (u_{\min}, \tau],
\end{equation}
where $\alpha := 4 - \frac{3}{2}q$ and $Y(s) := \gamma - s > 0$.

We compare $N$ against a rational subsolution of the form $\widetilde{N}(s) := \gamma W_1(s)/D(s)$ with $D(s) := Y(s) + c\theta(s)$, choosing $c$ so that the coefficient of $Y$ below becomes a multiple of $1 - 4\theta'$. This requires $1 + \alpha - c = c/4$, which determines
\[
  c := \frac{4}{5}(1+\alpha) = 4 - \frac{6}{5}q > 0,
\]
with $\alpha - c = -\frac{3}{10}q < 0$. Note that $D(s) > \gamma - \tau > 0$ and $\widetilde{N} \in C^1((u_{\min}, \tau])$. Using $W_1' = W_0$, $Y' = -1$, $D' = -1 + c\theta'$, $\theta W_0 = W_1$, and $\theta'(s) \ge 1/4$ from Lemma~\ref{lem:homothetic}(ii), we compute
\begin{align*}
  \frac{D^2}{\gamma}\bigl(Y\widetilde{N}' + \alpha\widetilde{N} - \gamma W_0\bigr)
  &= Y(W_0 D + W_1 - cW_1\theta') + \alpha W_1 D - W_0 D^2 \\
  &= W_1\bigl[(\alpha - c)D + Y - cY\theta'\bigr] \\
  &= W_1\left[\frac{c}{4}(1 - 4\theta')Y + c(\alpha - c)\theta\right] < 0.
\end{align*}
Subtracting this strict inequality from~\eqref{eq:ode-N} gives
\[
  \frac{d}{ds}\Bigl[Y(s)^{-\alpha}\bigl(N(s) - \widetilde{N}(s)\bigr)\Bigr] > 0 \qquad \text{on } (u_{\min}, \tau].
\]
As $r \to u_{\min}^+$, we have $N(r) \to 0$ and $0 < \widetilde{N}(r) \le \frac{\gamma}{\gamma-\tau}W_1(r) \to 0$, while $Y(r)^{-\alpha}$ approaches $(\gamma - u_{\min})^{-\alpha} > 0$. Therefore $N(\tau) > \widetilde{N}(\tau)$, that is,
\[
  w\delta > \frac{\gamma w\eta}{(\gamma - \tau) + c\eta},
\]
which rearranges to~\eqref{eq:subsol-bound}.
\end{proof}

We can now complete the proof of Theorem~\ref{thm:main}.

\begin{proof}[Proof of Theorem~\ref{thm:main}]
By Lemma~\ref{lem:efron-facet}, Lemma~\ref{lem:dupin-reg}, Proposition~\ref{prop:lift-zonotope}, Proposition~\ref{prop:half-range}, and Proposition~\ref{prop:two-func}, it remains to verify $\tau < g_3(\delta)$ in~\eqref{eq:tau-g3}. Suppose for contradiction that $\tau \ge g_3(\delta)$. Then, with $x = 1 - \delta \in (0,1)$,
\[
  \eta = \tau - \delta \ge \frac{1-x^3}{3x^2} = \frac{\delta(1+x+x^2)}{3x^2}.
\]

Set $z := 1 - x^3 \in (0,1)$. Combining our assumption with Lemma~\ref{lem:homothetic}(iii) gives
\[
  \frac{z}{3(1-z)} = \frac{1-x^3}{3x^3} \le \frac{\eta}{x} \le \frac{w^{1/3}}{3(1-w^{1/3})},
\]
which implies $z \le w^{1/3} \le 2^{-1/3}$ and hence $q^3 = 1 - w \le 1 - z^3$. In particular, $z^3 \le 1/2 < (4/5)^3$, so $z < 4/5$; consequently $x^3 = 1 - z > 1/5 > (4/7)^3$, giving $x > 4/7$.

Next, write $\gamma = \delta + \frac{x}{1-w}$ and $\gamma - \tau = \frac{x}{1-w} - \eta$. Using $\eta \ge \frac{\delta(1+x+x^2)}{3x^2}$ together with $1 + x - 2x^2 = \delta(1+2x)$, we find
\[
  \frac{\gamma}{\delta} - \frac{\gamma - \tau}{\eta}
  = 2 + \frac{x}{1-w}\left(\frac{1}{\delta} - \frac{1}{\eta}\right)
  \ge 2 + \frac{x(1+2x)}{(1-w)(1+x+x^2)}.
\]
Comparing this with Lemma~\ref{lem:subsolution}, subtracting $2$, and multiplying by $1 - w = q^3 > 0$ yields
\begin{equation}\label{eq:psi-q}
  \psi(x) := \frac{x(1+2x)}{1+x+x^2} < 2q^3 - \frac{6}{5}q^4.
\end{equation}

We bound the two sides of~\eqref{eq:psi-q} in terms of $z$. On the right-hand side, the identity $3q^4 - 4q^3 + 1 = (1-q)^2(3q^2 + 2q + 1) \ge 0$ gives $q^4 \ge \frac{4}{3}q^3 - \frac{1}{3}$, and hence
\[
  2q^3 - \frac{6}{5}q^4 \le \frac{2 + 2q^3}{5} \le \frac{4 - 2z^3}{5}.
\]
On the left-hand side, note that $(1+x+x^2)^2 = (1+x)(1+x+2x^2) + x^4 > (1+x)(1+x+2x^2)$. Since $x > 4/7$, we have $1 + x + 2x^2 > 1 + \frac{4}{7} + \frac{32}{49} = \frac{109}{49} > \frac{20}{9}$, so
\[
  \psi(x) = 1 - \frac{1-x^2}{1+x+x^2} = 1 - z\,\frac{1+x}{(1+x+x^2)^2} > 1 - \frac{9}{20}z.
\]
Substituting both bounds into~\eqref{eq:psi-q} gives $1 - \frac{9}{20}z < \frac{4 - 2z^3}{5}$, or equivalently $8z^3 + 4 < 9z$. However, by three-term AM--GM,
\[
  8z^3 + 4 = 8z^3 + 2 + 2 \ge 3(32z^3)^{1/3} = 6 \cdot 2^{2/3} z > 9z,
\]
since $(6 \cdot 2^{2/3})^3 = 864 > 729 = 9^3$. This contradiction completes the proof of Theorem~\ref{thm:main}.
\end{proof}

\end{document}